\documentclass[11pt,a4paper]{article}
\usepackage[left=27mm,right=27mm,top=23mm,bottom=23mm]{geometry}
\usepackage{fontspec,amsmath,unicode-math,graphicx,capt-of}
\newcommand{\R}{\mathbb R}
\usepackage[hidelinks,bookmarksnumbered]{hyperref}

\title{A characterization of wave breaking for the Novikov equation
on the real line in terms of the initial momentum}
\author{Song Liu\thanks{Email: \href{mailto:lius37@mail2.sysu.edu.cn}{\texttt{lius37@mail2.sysu.edu.cn}}.},
 Zhaonan Luo\thanks{Email: \href{mailto:luozhn7@mail.sysu.edu.cn}{\texttt{luozhn7@mail.sysu.edu.cn}}.}
 and Zhaoyang Yin\thanks{Email: \href{mailto:mcsyzy@mail.sysu.edu.cn}{\texttt{mcsyzy@mail.sysu.edu.cn}}.}\\[5pt]
 \small School of Science, Shenzhen Campus of Sun Yat-sen University,\\
 \small Shenzhen 518107, China}
\date{}
\begin{document}
\maketitle
\begin{abstract}
In this paper, we study strong solutions of the Novikov equation on the real line with initial data $u_0\in H^s(\R)$, $s>5/2$. We first prove that the strong solution breaks in finite time if the
initial momentum $m_0=u_0-u_0''$ takes both positive and negative values. When $m_0$ changes sign, let $T^*$ denote the first breaking time. Along each breaking characteristic, there is an integer $n\geq1$ such that $uu_x=-2n/(T^*-t)+O(1)$ as $t\uparrow T^*$. We also determine which breaking points carry an atom of the limiting measure of $u_x^4\,dx$.
\end{abstract}


\noindent\textit{The proofs of the main results have been verified in Lean~4.}

{\small\setlength{\parskip}{0pt}\tableofcontents\par}
\clearpage
\section{Introduction}
\subsection{The equation and previous results}
We consider the Cauchy problem for the Novikov equation on the real line,
\[
\begin{cases}
m_t+u^2m_x+3uu_xm=0,\qquad m=u-u_{xx}, &t>0,\ x\in\R,\\
u(0,x)=u_0(x), &x\in\R.
\end{cases}\tag{1.1}\label{eq:1.1}
\]
Here $u$ is the velocity and $m$ is the momentum. For $u_0\in H^s(\R)$, $s>3/2$, let $u$ be the maximal strong solution of \eqref{eq:1.1}, with lifespan $T^*\in(0,\infty]$, and set $m_0=u_0-u_0''$. Then
\[
u\in C\bigl([0,T^*);H^s(\R)\bigr)\cap C^1\bigl([0,T^*);H^{s-1}(\R)\bigr).
\]
Novikov \cite{1} derived the equation in a classification of integrable equations of Camassa--Holm type. Hone and Wang \cite{2} obtained a Lax pair and a bi-Hamiltonian structure for \eqref{eq:1.1}.

Ni and Zhou \cite{3} and Wu and Yin \cite{4} established local well-posedness in $H^s(\R)$ for $s>3/2$. At the critical index $s=3/2$, Guo, Liu, Molinet, and Yin \cite{8} proved norm inflation.

Global weak solutions were studied in \cite{11,13}. Chen, Chen, and Liu \cite{14} proved existence and uniqueness of global conservative weak solutions for initial data in $H^1(\R)\cap W^{1,4}(\R)$. Zhou, Yang, and Mu \cite{15} constructed global dissipative solutions.

For strong solutions, conservation of the $H^1$ norm ensures that the amplitude remains bounded throughout the lifespan. Wu and Yin \cite{4} showed that finite-time blow-up is characterized by $\|u_x(t)\|_{L^\infty}\to\infty$. For $s\geq2$, Jiang and Ni \cite[Theorem 2.1]{5} gave the more precise blow-up criterion
\[
\lim_{t\uparrow T^*}\inf_{x\in\R}(uu_x)(t,x)=-\infty.\tag{1.2}\label{eq:1.2}
\]

The sign of the initial momentum gives sufficient conditions for both global existence and finite-time wave breaking. Wu and Yin \cite{4} proved global existence when $m_0$ has one sign on $\R$ (see also Lai, Li, and Wu \cite{6} for global strong solutions). Their slope estimate reads
\[
\|u_x(t)\|_{L^\infty}\leq\frac{1}{\sqrt{2}}\|u_0\|_{H^1},\qquad t\geq0.
\]
For $u_0\in H^3(\R)$, Jiang and Ni \cite[Theorem 2.2]{5} proved finite-time blow-up and obtained an upper bound on the lifespan if there exists $x_0\in\R$ such that
\[
m_0(x)\geq0\quad(x<x_0),\quad m_0(x_0)=0,\quad m_0(x)\leq0\quad(x>x_0),\quad u_0(x_0)\geq0,
\]
with $m_0$ nonzero somewhere on each side of $x_0$. Their Theorem 2.4 gives finite-time blow-up when all signs are reversed. Along the characteristic issuing from $x_0$, the slope tends to $-\infty$ in the first case and to $+\infty$ in the second \cite{5}.

For the same sign arrangement, Yan, Li, and Zhang \cite{7} obtained finite-time blow-up and an upper bound on the lifespan under the condition
\[
u_0(x_0)u_0'(x_0)<-\tfrac12\|u_0\|_{H^1}^2.
\]
Chen, Guo, Liu, and Qu \cite[Theorem 3.1]{9} considered $m_0\in H^\sigma(\R)$, $\sigma>1/2$, with $m_0(x)>0$ for $x<x_0$ and $m_0(x)<0$ for $x>x_0$. Let $K_1$ be the constant defined in \cite[(3.10)]{9}. They proved finite-time blow-up if $u_0(x_0)>0$ and
\[
\frac{u_0(x_0)}{2}\bigl(u_0(x_0)^2-u_0'(x_0)^2\bigr)+K_1<0.
\]

Chen, Guo, Liu, and Qu \cite[Corollary 3.1]{9} also obtained a pointwise criterion without a sign assumption on $m_0$. For $u_0\in H^s(\R)$, $s>5/2$, their criterion gives finite-time blow-up when $u_0(x_0)>0$ and $u_0'(x_0)$ is sufficiently negative, with an explicit threshold depending on $u_0(x_0)$ and the conserved quantities. Zhu, Zhou, and Jin \cite{10} proved finite-time blow-up and obtained an upper bound on the lifespan when $\int_{\R}(\partial_x(u_0^2))^5\,dx$ falls below an explicit negative threshold determined by the initial data.

Concerning the location of singularities, Cai, Chen, Chen, and Shen \cite{16} proved that, for each $T>0$ and generic initial data, the conservative solution is $C^2$ away from finitely many characteristic curves on $[0,T]\times\R$. He, Luo, and Yin \cite{17} obtained local expansions near singular points of conservative solutions. For a class of smooth initial data satisfying prescribed profile conditions, Kim, Koo, Kwon, and Shim \cite{18} proved that the first gradient blow-up occurs at a unique spatial point, where a $C^{7/9}$ cusp forms.

For $u_0\in H^s(\R)$, $s>5/2$, we prove that the strong solution breaks in finite time if and only if $m_0$ takes both positive and negative values. At the first breaking time, every label at which the characteristic Jacobian vanishes lies in a bounded component of the zero set of $m_0$, and all labels in that component reach the same spatial point. We also determine the blow-up rate of $uu_x$ along each characteristic that degenerates at the first breaking time. A sharp pointwise criterion for wave breaking in terms of $u$ and $u_x$ follows in \hyperlink{corollary:3.3}{Corollary 3.3}.

\subsection{Main results}
\noindent\hypertarget{theorem:1.1}{\textbf{Theorem 1.1 (Momentum characterization of wave breaking).}} Let $u_0\in H^s(\R)$, $s>5/2$. The strong solution of \eqref{eq:1.1} is global if and only if $m_0$ has one sign on $\R$. Equivalently,
\[
 T^*<\infty\quad\Longleftrightarrow\quad m_0(a)m_0(b)<0\quad\text{for some }a<b.\tag{1.3}\label{eq:1.3}
\]
If $T^*<\infty$, the amplitude remains bounded and \eqref{eq:1.2} holds.

To describe where wave breaking first occurs, let $q(t,a)$ be the characteristic issuing from $a$,
\[
 q_t(t,a)=u^2(t,q(t,a)),\qquad q(0,a)=a.\tag{1.4}\label{eq:1.4}
\]
Here $a$ is a characteristic label and $q_a=\partial_a q$ is the characteristic Jacobian. When $T^*<\infty$, set $q(T^*,a)=\lim_{t\uparrow T^*}q(t,a)$.

\medskip\noindent\hypertarget{theorem:1.2}{\textbf{Theorem 1.2 (Characteristics at first breaking).}} Under the assumptions of \hyperlink{theorem:1.1}{Theorem 1.1}, suppose that $T^*<\infty$. Then there exists $a\in\R$ such that $q_a(t,a)\to0$ as $t\uparrow T^*$. Each such $a$ belongs to a bounded component $[l,r]$ of $m_0^{-1}(0)$, possibly a singleton. For every $\varepsilon>0$, there are $x\in(l-\varepsilon,l)$ and $y\in(r,r+\varepsilon)$ with $m_0(x)m_0(y)<0$. For every $b\in[l,r]$,
\[
 \lim_{t\uparrow T^*}q_a(t,b)=0,\qquad q(T^*,b)=q(T^*,l).\tag{1.5}\label{eq:1.5}
\]
Moreover, $\{b\in\R:q(T^*,b)=q(T^*,l)\}=[l,r]$.

For each such label $a$, there is an integer $n=n(a)\geq1$ such that
\[
 (uu_x)(t,q(t,a))=-\frac{2n}{T^*-t}+O(1)\qquad\text{as }t\uparrow T^*.\tag{1.6}\label{eq:1.6}
\]
Here $2n$ is the order of the zero at $T^*$ of the real-analytic extension of $t\mapsto\sqrt{q_a(t,a)}$.

\medskip\noindent\hypertarget{remark:1.3}{\textbf{Remark 1.3 (An example).}} Let $f(x)=\max\{x,0\}e^{-|x|}$. For $d\geq0$, set
\[
 m_0(x)=f(-x-d)-2e^{2d}f(x-d),\qquad u_0=\tfrac12 e^{-|\cdot|}*m_0.
\]
Then $m_0\in H^1(\R)$ and $u_0\in H^3(\R)$. The momentum is positive on $(-\infty,-d)$, vanishes on $[-d,d]$, and is negative on $(d,\infty)$. For this sign arrangement, \cite[Theorem 2.2]{5} requires $u_0(x_0)\geq0$ at some separating point $x_0\in[-d,d]$. Here, direct integration gives
\[
 u_0(x)=\tfrac18\bigl(e^{-(x+d)}-2e^{x+d}\bigr)<0,\qquad -d\leq x\leq d.
\]
\hyperlink{theorem:1.1}{Theorem 1.1} gives $T^*<\infty$. By \hyperlink{theorem:1.2}{Theorem 1.2}, wave breaking first occurs at a unique point $x_*$, with
\[
\{a\in\R:q(T^*,a)=x_*\}=[-d,d].
\]
Thus the same family gives a single breaking label when $d=0$ and a whole interval of breaking labels when $d>0$.

In \hyperlink{remark:1.3}{Remark~1.3}, the zero set of $m_0$ identifies exactly which
characteristics reach the first breaking point. More generally,
when $m_0$ changes sign, what can one determine from the initial
momentum about the time and nature of wave breaking?

\medskip
\noindent\textbf{Question 1.}
How can one determine the first breaking time $T^*$ from $m_0$?

\medskip
\noindent\textbf{Question 2.}
Along a characteristic that breaks at $T^*$, how does $m_0$
determine the rate at which $uu_x$ tends to $-\infty$?

\medskip
\noindent\textbf{Question 3.}
How does $m_0$ determine the sharp local H\"older exponent of
$u(T^*,\cdot)$ at a breaking point?

\subsection{Motivation and strategy}
Wu and Yin \cite{4} proved that initial momentum of one sign gives a global strong solution. To prove the converse, we must exclude a pair of initial momentum values of opposite signs in any global solution. For the Degasperis--Procesi equation, Luo, Ye, and Yin \cite{LuoYeYin2026} derived a pointwise restriction on global solutions and used it to exclude a positive momentum value to the left of a negative one. For the Novikov equation, the symmetry $u\mapsto-u$ reverses the momentum signs and preserves the characteristic speed $u^2$. We may therefore take the positive momentum value to lie on the left. The restriction on a global Novikov solution comes from the decay of its energy to the left of a moving characteristic.

Along the flow \eqref{eq:1.4}, the momentum satisfies $m(t,q(t,a))q_a(t,a)^{3/2}=m_0(a)$. In particular, for $a<b$,
\[
\int_{q(t,a)}^{q(t,b)}|m(t,x)|^{2/3}\,dx=\int_a^b|m_0(y)|^{2/3}\,dy.\tag{1.7}\label{eq:1.7}
\]
For a fixed label $b$, consider the one-sided energy
\[
E_b(t)=\int_{-\infty}^{q(t,b)}(u+u_x)^2(t,x)\,dx
=\int_{-\infty}^{q(t,b)}(u^2+u_x^2)(t,x)\,dx+u(t,q(t,b))^2.
\]
We prove that if the solution is global and $m_0$ is nonzero somewhere to the right of $b$, then
\[
\lim_{t\to\infty}E_b(t)=0.\tag{1.8}\label{eq:1.8}
\]
The proof expresses $E_b(t)$ as the squared $H^1$ distance from $u_0$ to a time-dependent subspace and establishes its decay using an integral operator determined by $m_0$.

Set $w=u-u_x$. If $m_0>0$ on $[a,b]$, the weighted estimate \eqref{eq:3.5} and the decay in \eqref{eq:3.4} imply that $w(t,q(t,b))>0$ for all sufficiently large $t$. The symmetry $u\mapsto-u$ gives the corresponding assertion when $m_0<0$. To compare labels of opposite signs, we use the one-sided identity in \cite{9}, written as
\[
2(\partial_t+u^2\partial_x)w=-u(u+u_x)w+\int_{-\infty}^x e^{y-x}w(t,y)^3\,dy.
\]
At the moving right endpoint of a suitable interval of positive momentum, the integral is positive for all sufficiently large times. The identity then propagates nonnegativity of $w$ to an interval on its right containing a fixed label of negative initial momentum. At that label $w$ must eventually be negative. This contradiction proves the necessity in \hyperlink{theorem:1.1}{Theorem 1.1}.

For a solution of finite lifespan, differentiating \eqref{eq:1.4} in $a$ gives
\[
(uu_x)(t,q(t,a))=\partial_t\log\sqrt{q_a(t,a)}.\tag{1.9}\label{eq:1.9}
\]
In Section 4 we construct the real-analytic extension of $t\mapsto\sqrt{q_a(t,a)}$ from the initial momentum. To determine $T^*$, it suffices to consider the left endpoints of the bounded zero-set components satisfying the sign condition in \hyperlink{theorem:1.2}{Theorem 1.2}. The earliest positive zero among the corresponding functions is $T^*$. At each degenerating label the zero has even order $2n$, and logarithmic differentiation gives \eqref{eq:1.6}.

The infimum of $uu_x$ over $x$ may be approached along labels that vary with $t$. Let $N$ be the largest order $n(a)$ among the first breaking labels. \hyperlink{proposition:5.2}{Proposition 5.2} gives an endpoint criterion for $(T^*-t)\inf_{x\in\R}(uu_x)(t,x)$ to tend to $-2N$. If $N=1$ or if $m_0$ changes sign only finitely many times on each bounded interval, then
\[
\inf_{x\in\R}(uu_x)(t,x)=-\frac{2N}{T^*-t}+O(1)\qquad\text{as }t\uparrow T^*.
\]

The quantity
\[
B(t,a)=u_x(t,q(t,a))q_a(t,a)^{1/4}
\]
has a terminal value at every label and is nonzero at each first breaking label. For any labels $l\leq r$,
\[
\int_{q(t,l)}^{q(t,r)}u_x(t,x)^4\,dx=\int_l^r B(t,a)^4\,da.\tag{1.10}\label{eq:1.10}
\]
By \hyperlink{proposition:5.4}{Proposition 5.4}, as $t\uparrow T^*$ the measures $u_x(t,x)^4\,dx$ converge against $C_0(\R)$ to the pushforward $\mu$ of $B(T^*,a)^4\,da$ under $q(T^*,\cdot)$. If $x_*$ is a breaking point with $\{a\in\R:q(T^*,a)=x_*\}=[l,r]$, then
\[
\mu(\{x_*\})=\int_l^r B(T^*,a)^4\,da.
\]
Thus $x_*$ is an atom of $\mu$ if and only if $l<r$. For a positive-length interval $[l,r]$, \hyperlink{corollary:5.5}{Corollary 5.5} gives a constant limiting density on the scale of the collapsing interval.

Section 2 recalls the local theory, conservation of energy, and the wave-breaking criterion, and derives the characteristic and momentum identities used below. Section 3 proves the momentum characterization in \hyperlink{theorem:1.1}{Theorem 1.1}. Section 4 locates the first degenerating labels and determines the blow-up rate along their characteristics, proving \hyperlink{theorem:1.2}{Theorem 1.2}. Section 5 studies the spatial infimum of $uu_x$ and the concentration of $u_x^4\,dx$ at first breaking.

\section{Preliminaries}
\subsection{Local theory and auxiliary results}

\noindent\hypertarget{lemma:2.1}{\textbf{Lemma 2.1}} (\cite{3,4}). \textit{Let $u_0\in H^s(\R)$ with $s>3/2$. The Cauchy problem \eqref{eq:1.1} has a unique maximal strong solution}
\[
u\in C\bigl([0,T^*);H^s(\R)\bigr)\cap C^1\bigl([0,T^*);H^{s-1}(\R)\bigr),
\]
\textit{where $T^*\in(0,\infty]$. On every compact subinterval of $[0,T^*)$, the solution depends continuously on the initial data.}

\medskip\noindent\hypertarget{lemma:2.2}{\textbf{Lemma 2.2}} (\cite[Theorem 2.1]{5}). \textit{Suppose $u_0\in H^s(\R)$ with $s\geq2$. If the maximal lifespan $T^*$ is finite, then}
\[
\lim_{t\uparrow T^*}\inf_{x\in\R}(uu_x)(t,x)=-\infty.\tag{2.1}\label{eq:2.1}
\]

\medskip\noindent\hypertarget{lemma:2.3}{\textbf{Lemma 2.3.}} \textit{Let $u$ be the strong solution with initial data $u_0\in H^s(\R)$, $s>5/2$. For $0\leq t<T^*$, its quadratic and quartic energies satisfy}
\[
\begin{aligned}
 E(t)&=\int_{\R}(u^2+u_x^2)(t,x)\,dx=E(0),\\
 F(t)&=\int_{\R}\left(u^4+2u^2u_x^2-\tfrac13u_x^4\right)(t,x)\,dx=F(0).
\end{aligned}
\tag{2.2}\label{eq:2.2}
\]
\textit{Moreover,}
\[
 \|u(t)\|_\infty^2\leq\tfrac12 E(0),\qquad
 \|u_x(t)\|_4^4\leq3\bigl(E(0)^2-F(0)\bigr). \tag{2.3}\label{eq:2.3}
\]
For $u_0\in H^3$, \eqref{eq:2.2}--\eqref{eq:2.3} follow from \cite{9}. For $5/2<s<3$, fix $0<t_1<T^*$ and choose $u_0^\varepsilon\in C_c^\infty(\R)$ converging to $u_0$ in $H^s(\R)$. By continuous dependence \cite[Theorem 3.1]{3}, the corresponding solutions $u^\varepsilon$ exist on $[0,t_1]$ for all sufficiently small $\varepsilon$, and
\[
 u^\varepsilon\longrightarrow u\quad\text{in }C([0,t_1];H^s).
\]
By persistence of regularity \cite[Theorem 2.12]{4}, each $u^\varepsilon$ is smooth on this interval. Both $u^\varepsilon$ and $u_x^\varepsilon$ thus converge in $C([0,t_1];L^2\cap L^4\cap L^\infty)$. Passing to the limit gives \eqref{eq:2.2}--\eqref{eq:2.3}.

In particular, \eqref{eq:2.2}--\eqref{eq:2.3} and the triangle inequality give
\[
 \sup_{0\leq t<T^*}\|u(t)-u_x(t)\|_4<\infty .
\]

We shall use the following theorem of Livšic in the proof of \hyperlink{proposition:3.1}{Proposition 3.1}.

\noindent\hypertarget{livsic-model}{\textbf{Lemma (Livšic)}} \cite[Theorem~7.1]{20}.
\textit{Let $A$ be a compact operator on a separable complex Hilbert space with $\sigma(A)=\{0\}$. Suppose that $A$ has no nonzero reducing subspace on which its restriction is self-adjoint. If, for some $\ell>0$ and some unit vector $e$,}
\[
 \frac{A-A^*}{2i}f=\ell(f,e)e\qquad\text{for every }f,
\]
\textit{then $A$ is unitarily equivalent to the operator on $L^2(0,\ell)$ given by}
\[
 (Jf)(x)=2i\int_x^\ell f(y)\,dy.
\]

\subsection{Characteristic and momentum identities}
For the remainder of this section, assume $u_0\in H^s(\R)$ with $s>5/2$, and let $q$ be the characteristic flow in \eqref{eq:1.4}.

\noindent\hypertarget{lemma:2.4}{\textbf{Lemma 2.4.}} \textit{For each $0\leq t<T^*$, the map $a\mapsto q(t,a)$ is an increasing $C^1$ diffeomorphism of $\R$. Its derivative is given by}
\[
q_a(t,a)=\exp\!\left(2\int_0^t(uu_x)(\tau,q(\tau,a))\,d\tau\right).\tag{2.4}\label{eq:2.4}
\]
\textit{The momentum satisfies}
\[
m(t,q(t,a))\,q_a(t,a)^{3/2}=m_0(a).\tag{2.5}\label{eq:2.5}
\]
\textit{Thus the momentum retains its initial sign along each characteristic.}

For $u_0\in H^3$, see \cite{4}. For $5/2<s<3$, let $q^\varepsilon$ denote the flow of $u^\varepsilon$. The convergence above and $H^s\hookrightarrow C_b^2$ imply, by \eqref{eq:1.4}, Gronwall's inequality and \eqref{eq:2.4} for the smooth solutions, that
\[
 \sup_{0\le t\le t_1}\bigl(\|q^\varepsilon-q\|_\infty+
 \|q_a^\varepsilon-q_a\|_\infty\bigr)\longrightarrow0.
\]
Here $q_a$ is given by differentiating \eqref{eq:1.4}. Since $m^\varepsilon\to m$ in $C([0,t_1];H^{s-2})$ and $H^{s-2}\hookrightarrow C_0(\R)$, \eqref{eq:2.5} follows at every label by passage to the limit.

Taking the logarithmic derivative in \eqref{eq:2.4} gives \eqref{eq:1.9},
\[
 (uu_x)(t,q(t,a))=\partial_t\log\sqrt{q_a(t,a)} .
\]
Since $q_t=u^2(t,q)$, \eqref{eq:2.3} gives, uniformly in $a$,
\[
 0\leq q(t,a)-q(r,a)\leq\tfrac12 E(0)(t-r),\qquad 0\leq r\leq t<T^* .
\]
In particular $q(T^*,a)=\lim_{t\uparrow T^*}q(t,a)$ exists when $T^*<\infty$.

\medskip\noindent\hypertarget{lemma:2.5}{\textbf{Lemma 2.5.}} \textit{For $a<b$ and $0\leq t<T^*$,}
\[
 \int_{q(t,a)}^{q(t,b)} |m(t,x)|^{2/3}\,dx
 =\int_a^b |m_0(y)|^{2/3}\,dy=:M_{ab}. \tag{2.6}\label{eq:2.6}
\]

\noindent\textit{Proof.} By \eqref{eq:2.5},
\[
 |m(t,q(t,y))|^{2/3}q_a(t,y)=|m_0(y)|^{2/3}.
\]
Integration over $[a,b]$ gives \eqref{eq:2.6}. \hfill$\mdlgwhtsquare$

\subsection{One-sided identities and energy estimates}
Set $D=\partial_t+u^2\partial_x$, $w=u-u_x$, and
\[
 L(t,x)=\int_{-\infty}^x e^{y-x}w(t,y)^3\,dy. \tag{2.7}\label{eq:2.7}
\]
The definitions give
\[
 (e^xw)_x=e^xm,\qquad (e^xL)_x=e^xw^3. \tag{2.8}\label{eq:2.8}
\]
The characteristic equation for $w$ in \cite{9} reads
\[
 2Dw=L-u(u+u_x)w. \tag{2.9}\label{eq:2.9}
\]

For $5/2<s<3$, integrate \eqref{eq:2.9} along $q^\varepsilon$ and pass to the limit. Indeed, $w^\varepsilon\to w$ uniformly on $[0,t_1]\times\R$, and \eqref{eq:2.7} gives $\|L^\varepsilon-L\|_\infty\leq\|(w^\varepsilon)^3-w^3\|_\infty$. The integrands along each characteristic converge uniformly in time.

Recall the one-sided energy introduced in Section 1,
\[
 E_b(t)=\int_{-\infty}^{q(t,b)}(u+u_x)^2(t,x)\,dx .
\]

\noindent\hypertarget{lemma:2.6}{\textbf{Lemma 2.6.}} \textit{For every $b\in\R$ and $0\leq t<T^*$,}
\[
 E_b(t)=\int_{-\infty}^{q(t,b)}(u^2+u_x^2)\,dx+u(t,q(t,b))^2, \tag{2.10}\label{eq:2.10}
\]
\[
 \int_{-\infty}^{q(t,b)}|w|^3\,dx\leq E_b(t)^{1/2}\|w(t)\|_4^2. \tag{2.11}\label{eq:2.11}
\]

\noindent\textit{Proof.} Integrating $2uu_x=(u^2)_x$ up to $q(t,b)$ gives \eqref{eq:2.10}. Since $(u+u_x)^2-w^2=2(u^2)_x$,
\[
 \int_{-\infty}^{q(t,b)}w^2\,dx
 =E_b(t)-2u(t,q(t,b))^2\leq E_b(t).
\]
Hence
\[
 \int_{-\infty}^{q(t,b)}|w|^3\,dx
 \leq\left(\int_{-\infty}^{q(t,b)}w^2\,dx\right)^{1/2}\|w(t)\|_4^2
 \leq E_b(t)^{1/2}\|w(t)\|_4^2 .
\]
\hfill$\mdlgwhtsquare$

The change $u\mapsto-u$ reverses the signs of $m,w,L$ and preserves the flow, since $q_t=u(t,q)^2$.

\subsection{A distance formula for the one-sided energy}
We express $E_b(t)$ as a squared $H^1$-distance determined by $u_0$, $b$, and $t$.
Let $H=H^1(\R;\R)$ with $(f,g)_H=\int_{\R}(fg+f_xg_x)\,dx$. Denote by $L_b$ and $R_b$ the closed subspaces of $H$ consisting of functions supported in $(-\infty,b]$ and $[b,\infty)$, respectively. Put
\[
 G(x)=\tfrac12e^{-|x|},\qquad
 I_m f(x)=\int_x^\infty m(y)f(y)\,dy,\qquad K_m f=G*(m I_m f).
\]
Since $G$ is the Green function of $1-\partial_x^2$, we have $(1-\partial_x^2)K_m f=mI_m f$. Hence
\[
 \|K_m f\|_{H^2}\leq C\|mI_m f\|_2
 \leq C\|m\|_2^2\|f\|_2 .
\]
For $1/2<\sigma\leq1$ and $m\in H^\sigma$, we also have
\[
 \|I_m f\|_\infty\leq\|m\|_2\|f\|_2,\qquad
 \|(I_m f)'\|_\infty=\|mf\|_\infty\leq C_\sigma\|m\|_{H^\sigma}\|f\|_H.
\]
Multiplication by a $W^{1,\infty}$ function is bounded on $H^\sigma$. Applying this to $m I_m f$ gives
\[
 \|K_m f\|_{H^{2+\sigma}}+\|K_m^* f\|_{H^{2+\sigma}}
 \leq C_\sigma\|m\|_{H^\sigma}^2\|f\|_H.
\]
For the adjoint the same estimate follows from $(1-\partial_x^2)K_m^*f=m(x)\int_{-\infty}^x m(y)f(y)\,dy$, by Fubini's theorem.

Since $(I_m f)_x=-mf$ and $I_m f(+\infty)=0$,
\[
 2(f,K_m f)_H=2\int_{\R}mf\,I_m f\,dx
 =-\int_{\R}\partial_x[(I_m f)^2]\,dx
 =\left(\int_{\R}mf\,dx\right)^2=(u,f)_H^2 .
\]
Polarization gives, for every $f\in H$,
\[
 (K_m+K_m^*)f=(u,f)_Hu. \tag{2.12}\label{eq:2.12}
\]

\noindent\hypertarget{lemma:2.7}{\textbf{Lemma 2.7.}} \textit{Assume $u_0\in H^3(\R)$ and let $K=K_{m_0}$. There exists a strongly continuous family of surjective linear isometries $W(t)$ on $H$, $0\leq t<T^*$, with $W(0)=I$. For each such $t$, $W(t)u_0=u(t)$ and, for every $b\in\R$,}
\[
 W(t)e^{-tK}L_b=L_{q(t,b)},\qquad
 W(t)e^{tK^*}R_b=R_{q(t,b)}. \tag{2.13}\label{eq:2.13}
\]

\noindent\textit{Proof.} Write $p=uu_x$. Let $P(t)f_0=f(t)$ solve
\[
 Df=pf-uI_m f,\qquad f(0)=f_0 .
\]
Fix $t_1<T^*$. By \eqref{eq:2.4}, $q_a$ and $1/q_a$ are bounded on $[0,t_1]\times\R$. Differentiating the flow a second time gives
\[
 q_{aat}=2p_x(t,q)q_a^2+2p(t,q)q_{aa},\qquad q_{aa}(0,a)=0.
\]
Since $p\in C([0,t_1];H^2)$, $q_{aa}$ is bounded there. Thus composition with the flow and its inverse is bounded on $H^1$ and $H^2$. Also
\[
 \|I_m f\|_\infty\leq\|m\|_2\|f\|_2,\qquad
 (I_m f)_x=-mf,\qquad (I_m f)_{xx}=-(mf)_x .
\]
The product rule gives $\|pf-uI_m f\|_{H^j}\leq C_{t_1}\|f\|_{H^j}$ for $j=1,2$. Solving the integral equation along $q$ forward and backward gives an invertible $P(t)$ on each space. For $f_0\in H^2$,
\[
 f\in C([0,t_1];H^2),\qquad f_t\in C([0,t_1];H^1).
\]
We carry out the calculations on $H^2$ and extend the operator identities to $H$ by density.

\smallskip\noindent\textit{Step 1. The energy identity.} Let $Dh=ph-uI_m h+r$. Integrating by parts, we obtain
\[
 \begin{aligned}
 (h,-u^2h_x+ph)_H
 &=\int_{\R}(2ph^2+p_xhh_x)\,dx
 =\int_{\R}m(u_xh^2-uhh_x)\,dx,\\
 (h,uI_m h)_H
 &=\int_{\R}(uh+u_xh_x)\,I_m h\,dx-\int_{\R}umhh_x\,dx\\
 &=\int_{\R}mh\,I_m h\,dx+\int_{\R}m(u_xh^2-uhh_x)\,dx .
 \end{aligned}
\]
In the first line the difference of the two integrands is
$\tfrac12[(u^2+u_x^2)h^2]_x$. Subtracting and using $(I_m h)_x=-mh$ gives
\[
 \frac{d}{dt}\|h\|_H^2=-2\int_{\R}mh\,I_m h\,dx+2(h,r)_H
 =-(u,h)_H^2+2(h,r)_H .
\]

Taking $r=0$ gives $\|P(t)f_0\|_H\leq\|f_0\|_H$. The estimate extends from $H^2$ to $H$ by density. Since $t\mapsto P(t)f_0$ is continuous in $H$ for $f_0\in H^2$, this uniform bound gives strong continuity of $P(t)$ on $H$.

\smallskip\noindent\textit{Step 2. Construction of the isometry.} We first show that $K_{m(t)}P(t)=P(t)K$. For $f=P(t)f_0$, put $v=K_m f$ and $M=v-v_{xx}=mI_m f$. Since $m\in C([0,t_1];H^1)$ and $m_t\in C([0,t_1];L^2)$, the product rule gives $M\in C([0,t_1];H^1)$ and $M_t\in C([0,t_1];L^2)$. Hence $v\in C([0,t_1];H^3)$ and $v_t\in C([0,t_1];H^2)$. Using $Dm=-3pm$ gives
\[
 (mf)_t+(u^2mf)_x=-umI_m f,\qquad D(I_m f)=-\int_x^\infty uM\,dy .
\]
Since $\int_x^\infty u(v-v_{xx})\,dy=I_m v+(uv_x-u_xv)(x)$,
\[
 DM=-3pM+m(u_xv-uv_x-I_m v).
\]
Direct differentiation gives
\[
 \begin{aligned}
 DM&=(1-\partial_x^2)Dv+4pv_{xx}+2p_xv_x,\\
 (1-\partial_x^2)(uI_m v)&=mI_m v+2u_xmv+u(mv)_x,\\
 p_{xx}&=4p-3u_xm-um_x.
 \end{aligned}
\]
It follows that
\[
 \begin{aligned}
 &(1-\partial_x^2)(pv-uI_m v)+4pv_{xx}+2p_xv_x\\
 &\quad=pM+4pv_{xx}-p_{xx}v-mI_m v-2u_xmv-u(mv)_x\\
 &\quad=-3pM+m(u_xv-uv_x-I_m v)=DM .
 \end{aligned}
\]
Thus $(1-\partial_x^2)(Dv-pv+uI_m v)=0$, and $Dv=pv-uI_m v$. Since $v(0)=Kf_0$, uniqueness yields $K_{m(t)}P(t)=P(t)K$.

Set $W(t)=P(t)e^{tK}$. The preceding $H^2$ estimate makes $K$ bounded on both $H$ and $H^2$, so $e^{tK}$ is norm-continuous on both spaces. Thus $W(t)$ is strongly continuous on $H$ and $W(0)=I$. For $h_0\in H^2$, the intertwining identity gives, with $h=W(t)h_0$,
\[
 Dh=ph-uI_m h+P(t)K e^{tK}h_0=ph-uI_m h+K_{m(t)}h.
\]
By Step 1 and \eqref{eq:2.12},
\[
 \frac{d}{dt}\|h\|_H^2=-(u,h)_H^2+2(h,K_m h)_H=0 .
\]
By density, $W(t)$ preserves the norm on $H$. Both factors are invertible, so $W(t)$ is onto. Moreover,
\[
 (1-\partial_x^2)(uI_m u)
 =mI_m u+3pm+u^2m_x=mI_m u-m_t .
\]
Hence $u_t=K_m u-uI_m u$ and $Du=pu-uI_m u+K_m u$. Uniqueness gives $u(t)=W(t)u_0$.

\smallskip\noindent\textit{Step 3. Transport of the supports.} Let
\[
 Dg=pg+u\int_{-\infty}^x mg\,dy,\qquad g(0)=g_0 .
\]
This equation has the same $H^1$ and $H^2$ bounds as the equation for $f$. Since
\[
 u\int_{-\infty}^x mg\,dy=-uI_m g+(u,g)_H u,
\]
polarization of the energy calculation in Step 1 gives
\[
 \frac{d}{dt}(f,g)_H=-(u,f)_H(u,g)_H+(f,u)_H(u,g)_H=0 .
\]
Therefore $g(t)=(P(t)^{-1})^*g_0$.

Fix $b$ and write $x_b(t)=q(t,b)$. For $N_+(t)=\int_{x_b}^\infty f^2\,dx$ and $N_-(t)=\int_{-\infty}^{x_b} g^2\,dx$, the boundary terms cancel since $x_b'(t)=u(t,x_b(t))^2$. Thus
\[
 \begin{aligned}
 N_+'&=4\int_{x_b}^\infty pf^2\,dx-2\int_{x_b}^\infty fu\int_x^\infty mf\,dy\,dx,\\
 N_-'&=4\int_{-\infty}^{x_b} pg^2\,dx+2\int_{-\infty}^{x_b} gu\int_{-\infty}^x mg\,dy\,dx .
 \end{aligned}
\]
On $x\geq x_b$, $\left|\int_x^\infty mf\,dy\right|\leq\|m\|_2N_+^{1/2}$ and $\int_{x_b}^\infty|fu|\,dx\leq\|u\|_2N_+^{1/2}$. The corresponding left-hand estimates give
\[
 |N_\pm'|\leq(4\|p\|_\infty+2\|u\|_2\|m\|_2)N_\pm .
\]
The integrated estimates extend from $H^2$ to $H$ by density. Gronwall's inequality forward and backward gives $N_\pm(0)=0$ if and only if $N_\pm(t)=0$. Consequently,
\[
 P(t)L_b=L_{x_b},\qquad (P(t)^{-1})^*R_b=R_{x_b} .
\]
Since $P=We^{-tK}$ and $(P^{-1})^*=We^{tK^*}$, this proves \eqref{eq:2.13}. \hfill$\mdlgwhtsquare$

\medskip\noindent\hypertarget{corollary:2.8}{\textbf{Corollary 2.8.}} \textit{Let $K=K_{m_0}$. For $b\in\R$ and $0\leq t<T^*$,}
\[
 E_b(t)=\operatorname{dist}_H(u_0,e^{tK^*}R_b)^2 . \tag{2.14}\label{eq:2.14}
\]

\noindent\textit{Proof.} First suppose $u_0\in H^3$. Put $z=q(t,b)$ and define $v(x)=u(t,x)$ for $x\leq z$ and $v(x)=u(t,z)e^{z-x}$ for $x>z$. Then $u(t)-v\in R_z$. For $\psi\in R_z$, $\psi(z)=0$ gives
\[
 (v,\psi)_H=\int_z^\infty(v-v_{xx})\psi\,dx-v_x(z+)\psi(z)=0 .
\]
By \eqref{eq:2.13}, the isometry of $W(t)$ and \eqref{eq:2.10},
\[
 \begin{aligned}
 \operatorname{dist}_H(u_0,e^{tK^*}R_b)^2
 &=\operatorname{dist}_H(u(t),R_z)^2=\|v\|_H^2\\
 &=\int_{-\infty}^z(u^2+u_x^2)\,dx+
   2u(t,z)^2\int_z^\infty e^{2(z-x)}\,dx\\
 &=\int_{-\infty}^z(u^2+u_x^2)\,dx+u(t,z)^2=E_b(t).
 \end{aligned}
\]
Now suppose $5/2<s<3$. Fix $t<T^*$ and use the approximation of Section 2.1. Write $m_0^\varepsilon=(1-\partial_x^2)u_0^\varepsilon$ and $K_\varepsilon=K_{m_0^\varepsilon}$. Expanding the difference $m_0^\varepsilon I_{m_0^\varepsilon}f-m_0 I_{m_0}f$ gives
\[
 \|K_\varepsilon-K\|_{H\to H^2}
 \leq C(\|m_0^\varepsilon\|_2+\|m_0\|_2)\|m_0^\varepsilon-m_0\|_2\longrightarrow0.
\]
The exponentials therefore converge in operator norm on $H$. For any nonempty $M\subset H$, $v\in H$ and boundedly invertible $S$ on $H$, taking the infimum of $\|S(v-y)\|_H$ over $y\in M$ gives
\[
 \frac{\operatorname{dist}_H(v,M)}{\|S^{-1}\|}
 \leq \operatorname{dist}_H(Sv,SM)
 \leq \|S\|\operatorname{dist}_H(v,M).
\]
Take $v=u_0$, $M=e^{tK^*}R_b$ and $S=e^{tK_\varepsilon^*}e^{-tK^*}$. Then $S^{\pm1}\to I$, $SM=e^{tK_\varepsilon^*}R_b$, and $\|u_0^\varepsilon-Su_0\|_H\to0$. Since distance to a set is $1$-Lipschitz, $\operatorname{dist}_H(u_0^\varepsilon,SM)\to\operatorname{dist}_H(u_0,M)$. On the other side of \eqref{eq:2.14}, $u^\varepsilon+u_x^\varepsilon\to u+u_x$ in $L^2$ at time $t$, so their squares converge in $L^1$. As $q^\varepsilon(t,b)\to q(t,b)$, integration up to these endpoints gives $E_b^\varepsilon(t)\to E_b(t)$. Passing to the limit in the smooth identity proves \eqref{eq:2.14}. \hfill$\mdlgwhtsquare$

\section{Proof of Theorem 1.1}

Throughout this section, $u_0\in H^s(\R)$ with $s>5/2$. We use $w=u-u_x$, the integral $L$ in \eqref{eq:2.7}, and the one-sided energy $E_b$ from Section 2.3.

\subsection{Decay of the one-sided energy}

\noindent\hypertarget{proposition:3.1}{\textbf{Proposition 3.1.}} \textit{Suppose that $T^*=\infty$. If $m_0$ is nonzero at some point of $(b,\infty)$, then}
\[
\lim_{t\to\infty}E_b(t)=0.
\]

\noindent\textit{Proof.} Let $K=K_{m_0}$. By \hyperlink{corollary:2.8}{Corollary 2.8}, it suffices to prove
\[
\lim_{t\to\infty}\operatorname{dist}_H\bigl(u_0,e^{tK^*}R_b\bigr)=0. \tag{3.1}\label{eq:3.1}
\]
We work in the complexification of $H=H^1(\R)$. Since $u_0$ is real and $K^*$ preserves real functions, complexification leaves the distance in \eqref{eq:3.1} unchanged.

\smallskip\noindent\textit{Step 1. Singular values of $K$.} Denote the singular values of a compact operator $A$, in decreasing order, by $s_n(A)$. We first prove
\[
\lim_{n\to\infty}n\,s_n(K)=0. \tag{3.2}\label{eq:3.2}
\]

For real $p,r\in L^2(\R)$, set
\[
T_{p,r}f(x)=p(x)\int_x^\infty r(y)f(y)\,dy.
\]
By Section 2.4, $Kf=G*(T_{m_0,m_0}f)$. For $p,r\ne0$, divide $\R$ into successive intervals $I_1,\ldots,I_n$ such that
\[
\int_{I_k}\left(\frac{|p|^2}{\|p\|_2^2}+\frac{|r|^2}{\|r\|_2^2}\right)dx
=\frac2n,\qquad 1\leq k\leq n.
\]
For $x\in I_k$, the contribution to $T_{p,r}f(x)$ from the intervals to the right of $I_k$ is
\[
p(x)\sum_{i>k}\int_{I_i}rf.
\]
This term defines an operator of rank at most $n$. The remaining operator is block diagonal, with
\[
\|\mathbf1_{I_k}T_{p,r}\mathbf1_{I_k}\|
\leq\|p\|_{L^2(I_k)}\|r\|_{L^2(I_k)}
\leq\frac{\|p\|_2\|r\|_2}{n}.
\]
The finite-rank approximation formula therefore gives
\[
s_{n+1}(T_{p,r})\leq\frac{\|p\|_2\|r\|_2}{n}.
\]

Put $m_R=\mathbf1_{[-R,R]}m_0$, and let $j_R:H\to L^2(-R,R)$ be the restriction map. The evaluation kernel of $H$ is $G(x-y)=\tfrac12e^{-|x-y|}$. Thus, for an orthonormal basis $(e_k)$ of $H$,
\[
\sum_k\|j_Re_k\|_2^2
=\int_{-R}^R\sum_k|e_k(x)|^2\,dx=2RG(0)<\infty.
\]
Hence $j_R$ is Hilbert--Schmidt, and $K_{m_R}=j_R^*T_{m_R,m_R}j_R$ is trace class, with the middle operator restricted to $(-R,R)$. In particular, $n\,s_n(K_{m_R})\to0$. Since
\[
\|f\|_2\leq\|f\|_H,\qquad \|G*g\|_H\leq\|g\|_2,
\]
restricting a finite-rank approximation of $T_{p,r}$ to $H$ and composing it with convolution by $G$ increases neither its rank nor its approximation error. Applying this observation to the two terms in
\[
(K-K_{m_R})f=G*(T_{m_0-m_R,m_0}f)+G*(T_{m_R,m_0-m_R}f),
\]
we obtain from the singular-value inequality for sums
\[
s_{3n+1}(K)\leq s_{n+1}(K_{m_R})+
\frac{1}{n}\bigl(\|m_0\|_2+\|m_R\|_2\bigr)\|m_0-m_R\|_2.
\]
Multiply by $n$, take the upper limit as $n\to\infty$, and then let $R\to\infty$. Monotonicity of $s_n(K)$ gives \eqref{eq:3.2}.

\smallskip\noindent\textit{Step 2. Spectral approximation of $u_0$.} Let $V$ be the closed span of the generalized eigenspaces of $K^*$ corresponding to $\operatorname{Re}\lambda>0$. We show that $u_0\in V$.

Since $V^\perp$ is invariant under $K$, put
\[
C=K|_{V^\perp},\qquad h=\operatorname{proj}_{V^\perp}u_0.
\]
Compressing \eqref{eq:2.12} to $V^\perp$ yields
\[
C+C^*=h\otimes h,\qquad
2\operatorname{Re}(Cf,f)_H=|(f,h)_H|^2,
\]
where $(h\otimes h)f=(f,h)_Hh$. In particular, every eigenvalue of $C$ has nonnegative real part. If $Cf=\lambda f$ with $\operatorname{Re}\lambda>0$, let $P_\lambda$ be the Riesz projection of $K$ at $\lambda$. Then
\[
P_\lambda f=f,\qquad \operatorname{ran}P_\lambda^*\subset V,\qquad
\|f\|_H^2=(f,P_\lambda^*f)_H=0,
\]
because $f\in V^\perp$. Thus every eigenvalue of $C$ lies on the imaginary axis.

Suppose $h\ne0$, and set
\[
U=\overline{\operatorname{span}}\{C^jh:j\geq0\}.
\]
This cyclic subspace is separable, and $C^*=h\otimes h-C$ shows that it reduces $C$. Set $A=i(C|_U)$. Then
\[
\frac{A-A^*}{2i}=\tfrac12 h\otimes h=\ell\,e\otimes e,\qquad e=h/\|h\|_H,\quad \ell=\tfrac12\|h\|_H^2>0.
\]
Let $M\subset U$ be a reducing subspace on which $A$ is self-adjoint. Then
\[
0=\bigl(\operatorname{Im}(A)f,f\bigr)_H
=\tfrac12|(f,h)_H|^2,\qquad f\in M.
\]
Hence $h\perp M$. Since $M$ reduces $C|_U$, it follows that $C^jh\perp M$ for every $j\geq0$, and therefore $M=\{0\}$.

If $f\in U$ satisfies $Cf=i\beta f$, $\beta\in\R$, then
\[
|(f,h)_H|^2=2\operatorname{Re}(Cf,f)_H=0,\qquad C^*f=-i\beta f.
\]
For $f\ne0$, its span would reduce $A$, with $A$ acting there as the real scalar $-\beta$. This contradicts the preceding paragraph. Thus $C|_U$ has no eigenvalues. Since $A$ is compact on the nonzero space $U$, it follows that $\sigma(A)=\{0\}$.

By \hyperlink{livsic-model}{Livšic's lemma in Section~2.1}, $A$ is unitarily equivalent to $2iJ_0$, where $(J_0f)(x)=\int_x^\ell f(y)\,dy$. For $\mu>0$, the equation $J_0^*J_0 f=\mu f$ is equivalent to
\[
 \mu f(x)=\int_0^x\!\int_z^\ell f(y)\,dy\,dz,
 \qquad\text{or, equivalently,}\qquad
 \mu f''=-f,\quad f(0)=f'(\ell)=0.
\]
The nonzero solutions are multiples of $\sin(x/\sqrt{\mu})$, with $\ell/\sqrt{\mu}=(n-\tfrac12)\pi$, $n\geq1$. Hence
\[
 s_n(C|_U)=s_n(A)=2s_n(J_0)=\frac{2\ell}{(n-\tfrac12)\pi}.
\]
Let $P_U$ denote the orthogonal projection onto $U$. For each operator $F$ on $H$ of rank less than $n$, $P_UF|_U$ has rank less than $n$ and
\[
 \|C|_U-P_UF|_U\|=\|P_U(K-F)|_U\|\leq\|K-F\|.
\]
Taking the infimum over $F$ gives $s_n(C|_U)\leq s_n(K)$. By \eqref{eq:3.2},
\[
0<\frac{2\ell}{\pi}
=\lim_{n\to\infty}n\,s_n(C|_U)
\leq\lim_{n\to\infty}n\,s_n(K)=0.
\]
This contradiction proves $h=0$, and hence $u_0\in V$.

\smallskip\noindent\textit{Step 3. Approximation from the right of $b$.} Fix $\delta>0$ such that the line $\operatorname{Re}\lambda=\delta$ does not meet $\sigma(K^*)$. Let $\Pi$ be the Riesz projection of $K^*$ corresponding to $\operatorname{Re}\lambda>\delta$. We claim that
\[
\Pi R_b=\operatorname{ran}\Pi. \tag{3.3}\label{eq:3.3}
\]

If \eqref{eq:3.3} fails, a nonzero linear functional on $\operatorname{ran}\Pi$ vanishes on $\Pi R_b$. Composing it with $\Pi$ and applying the Riesz representation theorem gives
\[
0\ne f_0\in\operatorname{ran}\Pi^*\cap R_b^\perp.
\]
The restriction of $K$ to $\operatorname{ran}\Pi^*$ is invertible. On this finite-dimensional space, define $f_{j+1}=K^{-1}f_j$ for $j\geq0$. Since $m_0\in H^{\min\{s-2,1\}}(\R)$, the estimate in Section 2.4 gives $f_j=Kf_{j+1}\in H^{\min\{s,3\}}(\R)\hookrightarrow C^2_b(\R)$, with
\[
f_j-f_j''=m_0I_{m_0}f_{j+1},\qquad
(I_{m_0}f_{j+1})'=-m_0f_{j+1}.
\]
Testing $f_0\perp R_b$ against $\varphi\in C_c^\infty(b,\infty)$ yields
\[
0=(f_0,\varphi)_H=\int_b^\infty(f_0-f_0'')\overline{\varphi}\,dx.
\]
Hence $f_0-f_0''=0$ on $(b,\infty)$.

Choose an open interval $J\subset(b,\infty)$ on which $m_0$ has no zero. On $J$, the two identities for $f_{j+1}$ give
\[
f_j-f_j''=0\quad\Longrightarrow\quad I_{m_0}f_{j+1}=0
\quad\Longrightarrow\quad f_{j+1}=0.
\]
Starting with $j=0$, we obtain
\[
f_j=I_{m_0}f_j=0\qquad\text{on }J,\quad j\geq1.
\]

The finite-dimensional span of $\{f_j:j\geq1\}$ is invariant under $K^{-1}$. The restriction of $K^{-1}$ to this span is injective and hence onto. Thus the span is also invariant under $K$ and contains $f_0=Kf_1$. Write a basis as a column $Y$. For some constant invertible matrix $A$,
\[
K^{-1}Y=AY,\qquad Z=I_{m_0}Y,
\]
where the operators act componentwise. By the definition of $K$,
\[
Y-Y''=m_0I_{m_0}(K^{-1}Y)=m_0AZ,\qquad Z'=-m_0Y.
\]
Since $Y=Y'=Z=0$ on $J$, uniqueness for this linear system gives $Y=0$ on $\R$. This contradicts $f_0\ne0$ and proves \eqref{eq:3.3}.

For $\Pi\ne0$, let $S_b:\operatorname{ran}\Pi\to R_b$ be a bounded right inverse of $\Pi|_{R_b}$. By spectral separation and the spectral radius formula, there exist $\eta>0$ and $c>0$ such that
\[
\bigl\|e^{tK^*}|_{\ker\Pi}\bigr\|\leq c e^{(\delta-\eta)t},\qquad
\bigl\|e^{-tK^*}|_{\operatorname{ran}\Pi}\bigr\|\leq c e^{-(\delta+\eta)t},
\qquad t\geq0.
\]
For $z\in\operatorname{ran}\Pi$, we have $S_be^{-tK^*}z\in R_b$ and $\Pi S_be^{-tK^*}z=e^{-tK^*}z$. Therefore
\[
\begin{aligned}
\operatorname{dist}_H(z,e^{tK^*}R_b)
&\leq\|e^{tK^*}S_be^{-tK^*}z-z\|_H\\
&=\|e^{tK^*}(I-\Pi)S_be^{-tK^*}z\|_H\\
&\leq c_\delta e^{-2\eta t}\|z\|_H.
\end{aligned}
\]

Given $\varepsilon>0$, Step 2 gives a finite sum $z$ of generalized eigenvectors of $K^*$ corresponding to eigenvalues with positive real part such that $\|u_0-z\|_H<\varepsilon$. For all sufficiently small admissible $\delta>0$, we have $z\in\operatorname{ran}\Pi$. The preceding estimate yields
\[
\begin{aligned}
\limsup_{t\to\infty}\operatorname{dist}_H(u_0,e^{tK^*}R_b)
&\leq\|u_0-z\|_H
+\limsup_{t\to\infty}\operatorname{dist}_H(z,e^{tK^*}R_b)\\
&<\varepsilon.
\end{aligned}
\]
Letting $\varepsilon\downarrow0$ proves \eqref{eq:3.1}. \hfill$\mdlgwhtsquare$

\subsection{Sign propagation along characteristics}

Write $x_a(t)=q(t,a)$ for the characteristic issuing from $a$.

\noindent\hypertarget{lemma:3.2}{\textbf{Lemma 3.2.}} \textit{Suppose that $T^*=\infty$ and $m_0(b)\ne0$. For all sufficiently large $t$, both $w(t,x_b(t))$ and $L(t,x_b(t))$ have the sign of $m_0(b)$.}

\noindent\textit{Proof.} By the symmetry $u\mapsto-u$, it suffices to consider $m_0(b)>0$. Choose $a<b$ such that $m_0>0$ on $[a,b]$. By continuity, $m_0$ is also positive at some point to the right of $b$. \hyperlink{proposition:3.1}{Proposition 3.1}, \eqref{eq:2.11}, and the uniform $L^4$ bound following \eqref{eq:2.3} give
\[
\int_{-\infty}^{x_b(t)}|w(t,x)|^3\,dx
\leq E_b(t)^{1/2}\|w(t)\|_4^2\longrightarrow0. \tag{3.4}\label{eq:3.4}
\]

\smallskip\noindent\textit{Step 1. A weighted estimate.} Fix $t$ and write $A=x_a(t)$, $B=x_b(t)$. Partition $[A,B]$ into intervals $I_k$ with left endpoint $A+k$ and length one, except possibly the last. On $I_k$ put $g(x)=e^{x-A-k}w(t,x)$. By \eqref{eq:2.5} and \eqref{eq:2.8}, $g'=e^{x-A-k}m\geq m>0$. For $\lambda>0$, H\"older's inequality gives
\[
\begin{aligned}
 \int_{I_k}m^{2/3}\,dx
 &\leq\left(\int_{I_k}\frac{g'}{(\lambda+|g|)^{3/2}}\,dx\right)^{2/3}
          \|\lambda+|g|\|_{L^3(I_k)}\\
 &\leq(4/\sqrt\lambda)^{2/3}\bigl(\lambda+\|g\|_{L^3(I_k)}\bigr),
\end{aligned}
\]
since $\int_{\R}(\lambda+|y|)^{-3/2}\,dy=4/\sqrt\lambda$. Taking $\lambda=\|g\|_{L^3(I_k)}>0$ and using $|g|\leq e|w|$, we obtain $\int_{I_k}m^{2/3}\,dx\leq C\|w\|_{L^3(I_k)}^{2/3}$. Summing and applying H\"older's inequality again gives
\[
\begin{aligned}
 M_{ab}
 &\leq C\sum_k e^{-2k/9}
       \left(\int_{I_k}e^{x-A}|w(t,x)|^3\,dx\right)^{2/9}\\
 &\leq C\left(\sum_{k\geq0}e^{-2k/7}\right)^{7/9}
       \left(\int_A^B e^{x-A}|w(t,x)|^3\,dx\right)^{2/9}.
\end{aligned}
\]
Thus, uniformly in $t$,
\[
 0<M_{ab}^{9/2}\leq C\int_A^B e^{x-A}|w(t,x)|^3\,dx . \tag{3.5}\label{eq:3.5}
\]
Bounding the weight by $e^{B-A}$ and using \eqref{eq:3.4} gives $B-A\to\infty$. The same argument applies to each positive-length closed subinterval of $[a,b]$.

\smallskip\noindent\textit{Step 2. The signs of $w$ and $L$.} If $w(t,B)\leq0$, then $(e^xw)_x=e^xm>0$ gives $w\leq0$ on $[A,B]$, and $e^x|w|$ is nonincreasing there. Hence, for $0\leq y\leq B-A$,
\[
 |w(t,A+y)|\leq e^{-y/2}|w(t,A+y/2)|.
\]
By \eqref{eq:3.5} and a change of variables,
\[
 M_{ab}^{9/2}\leq C\int_0^{B-A}e^{-y/2}|w(t,A+y/2)|^3\,dy
 \leq 2C\int_A^B |w(t,x)|^3\,dx .
\]
By \eqref{eq:3.4} this is impossible for large $t$. Thus $w(t,B)>0$ eventually. Since $m_0(a)>0$, applying the same argument on a positive-momentum interval ending at $a$ gives $w(t,A)>0$ eventually. Monotonicity of $e^xw$ then gives $w>0$ throughout $[A,B]$. By \eqref{eq:2.7} and \eqref{eq:3.5},
\[
 e^{B-A}L(t,B)
 =L(t,A)+\int_A^B e^{x-A}w(t,x)^3\,dx
 \geq L(t,A)+C^{-1}M_{ab}^{9/2}.
\]
Since $|L(t,A)|\leq\int_{-\infty}^A|w(t,x)|^3\,dx\to0$ by \eqref{eq:3.4}, we obtain $L(t,B)>0$ for all sufficiently large $t$. \hfill$\mdlgwhtsquare$

\medskip\noindent\textit{Proof of \hyperlink{theorem:1.1}{Theorem 1.1}.} If $m_0\geq0$ or $m_0\leq0$ on $\R$, global existence follows from Wu and Yin \cite{4}.

Conversely, suppose that $m_0$ takes both signs and $T^*=\infty$. Replacing $u$ by $-u$ if necessary, choose $b<d$ such that $m_0(b)>0>m_0(d)$. By \hyperlink{lemma:3.2}{Lemma 3.2}, there exists $T>0$ such that, for every $t\geq T$,
\[
w(t,x_b(t))>0,\qquad L(t,x_b(t))>0,\qquad w(t,x_d(t))<0.
\]

At time $T$, let $z$ be the first zero of $w(T,\cdot)$ to the right of $x_b(T)$. Then
\[
x_b(T)<z<x_d(T),\qquad w(T,x)>0\quad(x_b(T)\leq x<z).
\]
Applying the mean value theorem to $e^xw(T,x)$ on $[x_b(T),z]$, we obtain a label $y_0$ with $x_b(T)<q(T,y_0)<z$ such that
\[
e^{q(T,y_0)}m(T,q(T,y_0))
=-\frac{e^{x_b(T)}w(T,x_b(T))}{z-x_b(T)}<0.
\]
By \eqref{eq:2.5} and the choice of $z$,
\[
m_0(y_0)<0,\qquad\min_{b\leq y\leq y_0}w(T,q(T,y))>0.
\]
\hyperlink{lemma:3.2}{Lemma 3.2} at $y_0$ gives $w(t,q(t,y_0))<0$ for all sufficiently large $t$. Hence the continuous function
\[
t\longmapsto\min_{b\leq y\leq y_0}w(t,q(t,y))
\]
has a first zero $t_0>T$. Choose a minimizing label $y$ at $t_0$ and put $x_0=q(t_0,y)$. Along this fixed characteristic,
\[
Dw(t_0,x_0)=\lim_{t\uparrow t_0}
\frac{w(t_0,x_0)-w(t,q(t,y))}{t_0-t}\leq0.
\]

At $t_0$, we have $w(t_0,x_0)=0$ and $w(t_0,x)\geq0$ for $x_b(t_0)\leq x\leq x_0$. Writing $x_b=x_b(t_0)$, we obtain from \eqref{eq:2.9} and \eqref{eq:2.7}
\[
\begin{aligned}
2Dw(t_0,x_0)
&=L(t_0,x_0)\\
&=e^{x_b-x_0}L(t_0,x_b)+\int_{x_b}^{x_0}e^{x-x_0}w(t_0,x)^3\,dx\\
&>0.
\end{aligned}
\]
This contradiction proves \eqref{eq:1.3}. Finally, if $T^*<\infty$, estimate \eqref{eq:2.3} and \hyperlink{lemma:2.2}{Lemma 2.2} give
\[
\sup_{0\leq t<T^*}\|u(t)\|_\infty^2\leq\tfrac12E(0),\qquad
\lim_{t\uparrow T^*}\inf_{x\in\R}(uu_x)(t,x)=-\infty.
\]
This completes the proof of \hyperlink{theorem:1.1}{Theorem 1.1}. \hfill$\mdlgwhtsquare$

\medskip\noindent\hypertarget{corollary:3.3}{\textbf{Corollary 3.3.}} \textit{Under the assumptions of \hyperlink{theorem:1.1}{Theorem 1.1}, $T^*<\infty$ if and only if there exist $t_0\in[0,T^*)$ and $x_0\in\R$ such that}
\[
 (uu_x)(t_0,x_0)<-u(t_0,x_0)^2 .
\]
\textit{In particular, $u_0(x_0)u_0'(x_0)<-u_0(x_0)^2$ at some $x_0\in\R$ implies finite-time wave breaking. The coefficient $1$ is optimal.}

\noindent\textit{Proof.} If $T^*=\infty$, \hyperlink{theorem:1.1}{Theorem 1.1} and \eqref{eq:2.5} imply that $m(t)$ has one sign. Since $u=G*m$ and $|G'|\leq G$ almost everywhere,
\[
 |u_x|\leq G*|m|=|u|,\qquad uu_x\geq-u^2 .
\]
If $T^*<\infty$, \eqref{eq:1.2} and \eqref{eq:2.3} give a time $t_0<T^*$ and a point $x_0$ such that
\[
 (uu_x)(t_0,x_0)<-\tfrac12 E(0)\leq-u(t_0,x_0)^2 .
\]
For optimality, choose $0\ne m_0\in C_c^\infty(\R)$ with $m_0\geq0$ and take $u_0=G*m_0$. The solution is global by \hyperlink{theorem:1.1}{Theorem 1.1}. For $x>\sup\operatorname{supp}m_0$,
\[
 u_0(x)=\tfrac12e^{-x}\int_{\R}e^y m_0(y)\,dy>0,\qquad u_0'(x)=-u_0(x).
\]
Hence $u_0u_0'=-u_0^2<-c u_0^2$ there for every $c<1$. This also shows that equality at the threshold is compatible with global existence. \hfill$\mdlgwhtsquare$

\section{Proof of Theorem 1.2}

Let $u_0\in H^s(\R)$, $s>5/2$, and suppose that $T^*<\infty$. Along the characteristic issuing from $a$, \eqref{eq:1.9} gives
\[
(uu_x)(t,q(t,a))=\partial_t\log\sqrt{q_a(t,a)}.
\]
We determine the first zeros of the analytic extension of $t\mapsto\sqrt{q_a(t,a)}$ and their orders.

\subsection{The characteristic position and its derivative}

Recall $H=H^1(\R;\R)$, $G(x)=\tfrac12e^{-|x|}$, and $K=K_{m_0}$ from Section 2.4. For $t\geq0$ and $a\in\R$, let
\[
\nu(t,a)=\min_{g\in G(\cdot-a)+L_a}\|e^{-tK}g\|_H
\]
and denote the minimizer by $h(t,a)$. The minimizer exists and is unique because $L_a$ is closed and $e^{-tK}$ is boundedly invertible.

\medskip\noindent\hypertarget{lemma:4.1}{\textbf{Lemma 4.1.}} \textit{For $a\in\R$ and $0\leq t<T^*$,}
\[
\nu(t,a)^2=\frac12 e^{2(a-q(t,a))}.
\tag{4.1}\label{eq:4.1}
\]

\noindent\textit{Proof.} First suppose $u_0\in H^3$. Fix $a$ and write $h=h(t,a)$. The minimizing condition gives
\[
(e^{-tK}h,e^{-tK}\ell)_H=0,\qquad \ell\in L_a.
\]
Also $h\perp R_a$, since $L_a\perp R_a$ and $(G(\cdot-a),g)_H=g(a)=0$ for $g\in R_a$. Hence
\[
e^{-tK}h\perp e^{-tK}L_a,\qquad
e^{-tK}h\perp e^{tK^*}R_a.
\]
By \hyperlink{lemma:2.7}{Lemma 2.7} and \eqref{eq:2.13},
\[
W(t)e^{-tK}h\in (L_{q(t,a)}\oplus R_{q(t,a)})^\perp
=\operatorname{span}\{G(\cdot-q(t,a))\}.
\]
Since $W(t)$ is an isometry and $W(t)u_0=u(t)$,
\[
\begin{aligned}
(u_0,e^{-tK}h)_H^2
&=(u(t),W(t)e^{-tK}h)_H^2\\
&=\frac{\|e^{-tK}h\|_H^2}{\|G(\cdot-q(t,a))\|_H^2}
  \bigl(u(t),G(\cdot-q(t,a))\bigr)_H^2\\
&=2\nu(t,a)^2u(t,q(t,a))^2 .
\end{aligned}
\]

The normal equation for $h-G(\cdot-a)\in L_a$ has an analytic coefficient satisfying
\[
\|e^{-tK}\ell\|_H^2\geq e^{-2t\|K\|}\|\ell\|_H^2,\qquad \ell\in L_a.
\]
Thus $h$ is differentiable in $t$, with $h_t\in L_a$. Using the normal equation and \eqref{eq:2.12}, we obtain
\[
\begin{aligned}
\partial_t(\nu^2)
&=-2(Ke^{-tK}h,e^{-tK}h)_H\\
&=-(u_0,e^{-tK}h)_H^2
=-2\nu^2q_t(t,a).
\end{aligned}
\]
At $t=0$, $G(\cdot-a)\perp L_a$, so $\nu(0,a)^2=\tfrac12$. Integration gives \eqref{eq:4.1} in this case.

For $5/2<s<3$, fix $t<T^*$ and $a\in\R$. Apply the distance estimate in the proof of \hyperlink{corollary:2.8}{Corollary 2.8} with
\[
 v=0,\qquad M=e^{-tK}\bigl(G(\cdot-a)+L_a\bigr),\qquad
 S=e^{-tK_\varepsilon}e^{tK}.
\]
Since $S^{\pm1}\to I$, we have $\nu^\varepsilon(t,a)=\operatorname{dist}_H(0,SM)\to\operatorname{dist}_H(0,M)=\nu(t,a)$. By Section 2.2, $q^\varepsilon(t,a)\to q(t,a)$, so \eqref{eq:4.1} follows by taking limits in the smooth identity. \hfill$\mdlgwhtsquare$

\medskip
By \hyperlink{lemma:4.1}{Lemma 4.1},
\[
q(t,a)=a-\log\bigl(\sqrt2\,\nu(t,a)\bigr),\qquad
q_a(t,a)=1-\frac{\partial_a(\nu(t,a)^2)}{2\nu(t,a)^2},
\qquad t<T^*.
\tag{4.2}\label{eq:4.2}
\]
We compute the derivative on the right. Put $z(\tau,\cdot)=e^{-\tau K^*}u_0$. From the definition of $K$ in Section 2.4,
\[
(1-\partial_x^2)K^*g
=m_0(x)\int_{-\infty}^x m_0(y)g(y)\,dy.
\]
Put $r=\min\{s,3\}$. The estimate in Section 2.4 with $\sigma=r-2$ gives $K^*:H\to H^r$. Since $u_0\in H^r$ and $K^*$ is bounded on $H^r$, $z$ is analytic in time with values in $H^r\hookrightarrow C_b^2(\R)$.

\medskip\noindent\hypertarget{lemma:4.2}{\textbf{Lemma 4.2.}} \textit{For $t\geq0$ and $a\in\R$, define}
\[
j(t,a)=\frac{1}{\sqrt2\,\nu(t,a)}
\left[
1-\int_0^t
(z-z_x)(\tau,a)\,
\bigl(z(\tau,\cdot),h(t,a)\bigr)_H\,d\tau
\right].
\tag{4.3}\label{eq:4.3}
\]
\textit{Then $j(t,a)=\sqrt{q_a(t,a)}$ for $0\leq t<T^*$. For each $a$, $j(\cdot,a)$ is real analytic for $t>0$. Both $j$ and $j_t$ are continuous in $(t,a)$, with one-sided values at $t=0$. For every $T>0$,}
\[
\lim_{|a|\to\infty}\sup_{0\leq t\leq T}|j(t,a)-1|=0,
\qquad
\sup_{\substack{0\leq t\leq T\\a\in\R}}|j_t(t,a)|<\infty.
\tag{4.4}\label{eq:4.4}
\]

\noindent\textit{Proof.} By \eqref{eq:2.12},
\[
\frac{d}{d\tau}\|e^{-\tau K}g\|_H^2
=-\bigl(z(\tau,\cdot),g\bigr)_H^2.
\]
Therefore
\[
\|e^{-tK}g\|_H^2
=\|g\|_H^2-\int_0^t\bigl(z(\tau,\cdot),g\bigr)_H^2\,d\tau.
\tag{4.5}\label{eq:4.5}
\]
Polarizing \eqref{eq:4.5} and using the normal equation for $h=h(t,a)$, we find
\[
(h,\ell)_H
=\int_0^t\bigl(z(s,\cdot),h\bigr)_H
          \bigl(z(s,\cdot),\ell\bigr)_H\,ds,
\qquad \ell\in L_a.
\]
Take $\ell=h-G(\cdot-a)$. Since $h(a)=\tfrac12$ and $(z(s,\cdot),G(\cdot-a))_H=z(s,a)$, \eqref{eq:4.5} gives
\[
\nu(t,a)^2
=\frac12-\int_0^t z(s,a)\bigl(z(s,\cdot),h(t,a)\bigr)_H\,ds.
\tag{4.6}\label{eq:4.6}
\]

To differentiate \eqref{eq:4.6} in $a$, we first derive an integral equation for $\tau\mapsto(z(\tau,\cdot),h(t,a))_H$. Fix $t>0$. For $0<\tau<t$, choose
\[
\ell(x)=
\begin{cases}
z(\tau,x)-z(\tau,a)e^{x-a},&x<a,\\
0,&x\geq a.
\end{cases}
\]
Then $\ell\in L_a$ and $z(\tau,\cdot)-\ell\perp L_a$. Since $h-G(\cdot-a)\in L_a$,
\[
\begin{aligned}
(h,z(\tau,\cdot)-\ell)_H
&=(G(\cdot-a),z(\tau,\cdot)-\ell)_H\\
&=z(\tau,a).
\end{aligned}
\]
Integration by parts on $(-\infty,a)$ gives
\[
(z(s,\cdot),\ell)_H
=\int_{-\infty}^a(z-z_x)(\tau,x)(z-z_x)(s,x)\,dx.
\]
Substitution in the normal equation shows that the operator
\[
(Ag)(\tau)
=g(\tau)-\int_0^t
\left[\int_{-\infty}^a
(z-z_x)(\tau,x)(z-z_x)(s,x)\,dx\right]g(s)\,ds
\tag{4.7}\label{eq:4.7}
\]
maps $\tau\mapsto(z(\tau,\cdot),h)_H$ to $\tau\mapsto z(\tau,a)$.

We establish a lower bound for $A$ on $L^2(0,t)$. From \eqref{eq:4.5},
\[
\int_0^t(z(s,\cdot),v)_H^2\,ds
\leq(1-e^{-2t\|K\|})\|v\|_H^2.
\]
By duality and the identity $\|v-v_x\|_2=\|v\|_H$ on $\R$,
\[
\begin{aligned}
\langle(I-A)g,g\rangle
&=\int_{-\infty}^a
  \left|\int_0^t(z-z_x)(s,x)g(s)\,ds\right|^2dx\\
&\leq\left\|\int_0^t z(s,\cdot)g(s)\,ds\right\|_H^2\\
&\leq(1-e^{-2t\|K\|})\|g\|_{L^2(0,t)}^2.
\end{aligned}
\]
Here $\langle\cdot,\cdot\rangle$ denotes the inner product in $L^2(0,t)$. Thus $A$ is self-adjoint and
\[
A\geq e^{-2t\|K\|}I,\qquad
(A^{-1}z(\cdot,a))(\tau)=(z(\tau,\cdot),h)_H.
\tag{4.8}\label{eq:4.8}
\]

For the following differentiation write $z=z(\cdot,a)$ and $k=(z-z_x)(\cdot,a)$. Differentiating the upper limit in \eqref{eq:4.7} gives
\[
\partial_a(Ag)(\tau)=-k(\tau)\langle k,g\rangle.
\]
Since $\partial_a z=z-k$,
\[
\partial_a(A^{-1}z)
=A^{-1}z-\bigl(1-\langle k,A^{-1}z\rangle\bigr)A^{-1}k.
\]
Writing \eqref{eq:4.6} as $\nu^2=\tfrac12-\langle z,A^{-1}z\rangle$, we obtain
\[
\begin{aligned}
\partial_a(\nu^2)
&=-2\langle z,A^{-1}z\rangle
  +2\langle k,A^{-1}z\rangle-\langle k,A^{-1}z\rangle^2,\\
2\nu^2-\partial_a(\nu^2)
&=\bigl(1-\langle k,A^{-1}z\rangle\bigr)^2.
\end{aligned}
\]
Equations \eqref{eq:4.2}, \eqref{eq:4.3}, and \eqref{eq:4.8} give $q_a=j^2$ for $t<T^*$. Since $j(0,a)=1$ and $q_a>0$ by \eqref{eq:2.4}, $j=\sqrt{q_a}$ throughout the strong existence interval.

To estimate $j_t$ uniformly in $a$, set $\tau=t\sigma$. On the fixed interval $0<\sigma<1$, the kernel of $I-A$ becomes
\[
t\int_{-\infty}^{a}
(z-z_x)(t\sigma,x)(z-z_x)(t\eta,x)\,dx,
\qquad 0<\sigma,\eta<1.
\]
In the following estimates $A$ denotes the resulting operator on $L^2(0,1)$. The kernel is analytic in $t$, including at $t=0$. For $0\leq t\leq T$, its first time derivative is bounded uniformly in $a,\sigma,\eta$ by
\[
\sup_{0\leq\tau\leq T}\|z(\tau)\|_H^2
+2T\sup_{0\leq\tau\leq T}\|z(\tau)\|_H
    \sup_{0\leq\tau\leq T}\|z_\tau(\tau)\|_H.
\]
By \eqref{eq:4.8} and $\partial_tA^{-1}=-A^{-1}(\partial_tA)A^{-1}$, both $A^{-1}$ and $\partial_tA^{-1}$ are uniformly bounded. In particular,
\[
\partial_t[A^{-1}z(t\,\cdot,a)]
=(\partial_tA^{-1})z(t\,\cdot,a)
+A^{-1}[\,\sigma\mapsto\sigma z_\tau(t\sigma,a)\,]
\]
is uniformly bounded in $L^2(0,1)$.

Under this change of variables, the integrals in \eqref{eq:4.3} and \eqref{eq:4.6} each acquire a factor $t$. Differentiating them on the fixed interval and using $z,z_\tau\in C([0,T];H^r)$, we obtain
\[
\sup_{\substack{0\leq t\leq T\\a\in\R}}
\left(
 |\partial_t(\nu^2)|
 +|\sqrt2\,\nu j|
 +|\partial_t(\sqrt2\,\nu j)|
\right)<\infty.
\]
Moreover,
\[
\nu(t,a)\geq e^{-t\|K\|}
\min_{g\in G(\cdot-a)+L_a}\|g\|_H
=\frac{e^{-t\|K\|}}{\sqrt2}.
\]
The bound for $j_t$ in \eqref{eq:4.4} follows from
\[
j_t
=\frac{\partial_t(\sqrt2\,\nu j)}{\sqrt2\,\nu}
-\frac{j}{2\nu^2}\,\partial_t(\nu^2).
\]
On the fixed interval, $A^{-1}$ depends analytically on $t$ by \eqref{eq:4.8}. Equations \eqref{eq:4.6} and \eqref{eq:4.3}, together with $\nu>0$, give the analyticity of $j(\cdot,a)$. Joint continuity of $j,j_t$ follows from the rescaled kernel formula.

Finally, $z([0,T])$ is compact in $H^r$. Hence
\[
\sup_{0\leq\tau\leq T}
\bigl(|z(\tau,a)|+|z_x(\tau,a)|\bigr)\longrightarrow0
\qquad\text{as }|a|\to\infty.
\]
By \eqref{eq:4.8}, $A^{-1}z(t\,\cdot,a)\to0$ in $L^2(0,1)$, uniformly in $t\in[0,T]$. Equations \eqref{eq:4.6} and \eqref{eq:4.3} give $\nu^2\to\tfrac12$ and $j\to1$ uniformly on the same interval. This proves \eqref{eq:4.4}. \hfill$\mdlgwhtsquare$

\subsection{The labels at first breaking}

\noindent\hypertarget{lemma:4.3}{\textbf{Lemma 4.3.}} \textit{Suppose $j(T^*,a_*)=0$. Then the zero of $j(\cdot,a_*)$ at $T^*$ has finite even order. Let $I$ be a compact interval containing $a_*$ on which $j(T^*,\cdot)=0$, allowing $I=\{a_*\}$. There are an open interval $U\supset I$ and a continuous weight $\omega>0$ on $U$ such that, for $a\in U$,}
\[
j(T^*,a)=0
\quad\Longleftrightarrow\quad
\int_{a_*}^{a}\omega(s)m_0(s)\,ds=0.
\tag{4.9}\label{eq:4.9}
\]
\textit{The integral in \eqref{eq:4.9} is either nonnegative on $U$ or nonpositive on $U$.}

\noindent\textit{Proof.} Fix $t>0$. Write $z=z(\cdot,a)$, $k=(z-z_x)(\cdot,a)$, and let $A$ act on $L^2(0,t)$ as in \eqref{eq:4.7}. Put
\[
(Vg)(\tau)=\int_0^\tau g(s)\,ds,\qquad
p(\tau,a)=1-\int_0^\tau\int_{-\infty}^a m_0(x)z(s,x)\,dx\,ds.
\]
Since $z_\tau=-K^*z$ and $z(0)=u_0$, the formula for $K^*$ gives
\[
z-z_{xx}=m_0(a)p,\qquad
\partial_a k=-k+m_0(a)p,\qquad
\partial_a p=-m_0(a)Vz.
\tag{4.10}\label{eq:4.10}
\]

To obtain the square in \eqref{eq:4.13}, we prove the following identity and evaluate its quadratic form at $A^{-1}z$:
\[
VA+AV^*=p\otimes p+k\otimes Vz+Vz\otimes k,
\tag{4.11}\label{eq:4.11}
\]
where $(v\otimes w)g=\langle w,g\rangle v$. By \eqref{eq:4.7}, \eqref{eq:4.10}, and $\partial_a(Vz)=Vz-Vk$,
\[
\begin{aligned}
\partial_a\bigl(p\otimes p+k\otimes Vz+Vz\otimes k\bigr)
&=-Vk\otimes k-k\otimes Vk\\
&=\partial_a(VA+AV^*).
\end{aligned}
\]
As $a\to-\infty$, $p\to1$ and $k,Vz\to0$ in $L^2(0,t)$, while
\[
\|I-A\|\leq\int_0^t\int_{-\infty}^a
|(z-z_x)(s,x)|^2\,dx\,ds\longrightarrow0.
\]
In this limit \eqref{eq:4.11} reduces to $V+V^*=1\otimes1$, where $1$ is the constant function on $(0,t)$. This proves \eqref{eq:4.11}.

Set
\[
e=\langle p,A^{-1}z\rangle,\qquad
f=\langle Vz,A^{-1}z\rangle.
\]
Applying \eqref{eq:4.11} to $A^{-1}z$ and using \eqref{eq:4.3} and \eqref{eq:4.8}, we obtain
\[
AV^*A^{-1}z=pe+kf-\sqrt2\,\nu j\,Vz.
\tag{4.12}\label{eq:4.12}
\]
Taking the inner product with $A^{-1}z$ gives
\[
f=e^2+\langle k,A^{-1}z\rangle f-\sqrt2\,\nu jf
=e^2+(1-2\sqrt2\,\nu j)f.
\]
Therefore
\[
e^2=2\sqrt2\,\nu f j.
\tag{4.13}\label{eq:4.13}
\]
By \eqref{eq:4.7}, \eqref{eq:4.8}, \eqref{eq:4.10}, and the time rescaling in \hyperlink{lemma:4.2}{Lemma 4.2}, $e$ and $f$ are analytic in $t>0$ and continuously differentiable in $a$.

By \eqref{eq:4.13}, $f\geq0$ for $t<T^*$, and hence $f(T^*,a)\geq0$. Fix $a$ with $j(T^*,a)=0$. Then $e(T^*,a)=0$. If $f(T^*,a)=0$, \eqref{eq:4.12} gives
\[
AV^*A^{-1}z=0
\quad\Longrightarrow\quad
V^*A^{-1}z=0
\quad\Longrightarrow\quad
A^{-1}z=0,
\]
where we used \eqref{eq:4.8} and $(V^*g)'=-g$. But \eqref{eq:4.3} and \eqref{eq:4.8} then give
\[
0=\sqrt2\,\nu j=1-\langle k,A^{-1}z\rangle=1.
\]
Thus $f(T^*,a)>0$.

At the fixed label $a_*$, \eqref{eq:4.13} gives
\[
j(t,a_*)=\frac{e(t,a_*)^2}{2\sqrt2\,\nu(t,a_*)f(t,a_*)},
\qquad
\nu(T^*,a_*)f(T^*,a_*)>0.
\]
Since $e(\cdot,a_*)$ is analytic and nonzero immediately before $T^*$, its zero at $T^*$ has finite order $n\geq1$. The zero of $j(\cdot,a_*)$ therefore has order $2n$.

To prove \eqref{eq:4.9}, choose $\delta>0$ and an open interval $U\supset I$ such that $f>0$ on $[T^*-\delta,T^*]\times U$. This is possible by compactness of $I$. By \eqref{eq:4.13},
\[
e^2=2\sqrt2\,\nu f j>0
\qquad\text{on }(T^*-\delta,T^*)\times U.
\]
This set is connected. Hence, by continuity, $e(T^*,\cdot)$ is either nonnegative on $U$ or nonpositive on $U$.

Differentiating $e$ in $a$, using \eqref{eq:4.10} and the formula for $\partial_a(A^{-1}z)$ in \hyperlink{lemma:4.2}{Lemma 4.2}, yields
\[
\partial_a e
=e-\sqrt2\,\nu j\langle p,A^{-1}k\rangle-m_0f
=\left(1-\frac{e}{2f}\langle p,A^{-1}k\rangle\right)e-m_0f.
\]
Fix $t=T^*$. Choose $\omega>0$ on $U$ by
\[
\partial_a\log\frac{\omega}{f}
=-1+\frac{e}{2f}\langle p,A^{-1}k\rangle,
\qquad \omega(a_*)=f(a_*).
\]
Since $e(a_*)=0$,
\[
\partial_a\!\left(\frac{\omega e}{f}\right)=-\omega m_0,
\qquad
\frac{\omega(a)e(a)}{f(a)}
=-\int_{a_*}^{a}\omega(s)m_0(s)\,ds.
\]
Both $\omega$ and $f$ are positive on $U$. Thus \eqref{eq:4.13} proves \eqref{eq:4.9}, and the sign of $e(T^*,\cdot)$ gives the asserted sign of the integral throughout $U$. \hfill$\mdlgwhtsquare$

\medskip\noindent\textit{Proof of \hyperlink{theorem:1.2}{Theorem 1.2}.} \textit{Existence of a degenerating label.} Since $q(t,\cdot)$ is onto, \hyperlink{lemma:2.2}{Lemma 2.2} and \eqref{eq:1.9} give
\[
\inf_{a\in\R}\frac{j_t(t,a)}{j(t,a)}
=\inf_{x\in\R}(uu_x)(t,x)
\longrightarrow-\infty
\qquad\text{as }t\uparrow T^*.
\]
Choose $t_i\uparrow T^*$ and $a_i\in\R$ such that $j_t(t_i,a_i)/j(t_i,a_i)\to-\infty$. The uniform bound for $j_t$ in \eqref{eq:4.4} gives $j(t_i,a_i)\to0$. The far-field estimate in \eqref{eq:4.4} gives $R>0$ such that
\[
j(t,a)\geq\tfrac12,\qquad 0\leq t\leq T^*,\quad |a|\geq R.
\]
Thus $|a_i|<R$ for all sufficiently large $i$. Passing to a subsequence and using continuity, we obtain a label at which $j(T^*,\cdot)$ vanishes.

\smallskip\noindent\textit{Location of the degenerating labels.} Now fix any $a_*\in\R$ with $j(T^*,a_*)=0$. Apply \hyperlink{lemma:4.3}{Lemma 4.3} with $I=\{a_*\}$. If $m_0(a_*)\ne0$, then $\omega m_0$ has a fixed strict sign near $a_*$. The integral
\[
\int_{a_*}^{a}\omega(s)m_0(s)\,ds
\]
would take opposite signs on the two sides of $a_*$, contrary to \hyperlink{lemma:4.3}{Lemma 4.3}. Hence $m_0(a_*)=0$.

Consider the component of $m_0^{-1}(0)$ containing $a_*$. Its labels at which $j(T^*,\cdot)$ vanishes form a relatively closed set. This set is also relatively open. Indeed, if $b$ is such a label, then for every nearby $a$ in the component, \eqref{eq:4.9} with base point $b$ gives
\[
\int_b^a\omega(s)m_0(s)\,ds=0,
\qquad\text{hence}\qquad j(T^*,a)=0.
\]
By connectedness, $j(T^*,\cdot)$ vanishes throughout the component. Since $j(T^*,a)\to1$ as $|a|\to\infty$ by \eqref{eq:4.4}, this component is bounded. Write it as $[l,r]$, allowing $l=r$.

For any fixed $a<b$, \hyperlink{lemma:4.2}{Lemma 4.2} and continuity on $[0,T^*]\times[a,b]$ give
\[
q(T^*,b)-q(T^*,a)
=\lim_{t\uparrow T^*}\int_a^b j(t,s)^2\,ds
=\int_a^b j(T^*,s)^2\,ds.
\]
Since $j(T^*,\cdot)=0$ on $[l,r]$, it follows that, for every $b\in[l,r]$,
\[
\lim_{t\uparrow T^*}q_a(t,b)=0,\qquad
q(T^*,b)=q(T^*,l).
\tag{4.14}\label{eq:4.14}
\]
This proves \eqref{eq:1.5}.

For $b>r$, the maximality of $[l,r]$ gives an $s\in(r,b)$ with $m_0(s)\ne0$. Hence $j(T^*,s)>0$, since $j(T^*,\cdot)\geq0$ and each of its zeros is a zero of $m_0$. By continuity,
\[
q(T^*,b)-q(T^*,r)=\int_r^b j(T^*,s)^2\,ds>0.
\]
The same argument gives $q(T^*,b)<q(T^*,l)$ for $b<l$. Therefore
\[
\{b\in\R:q(T^*,b)=q(T^*,l)\}=[l,r].
\]

\smallskip\noindent\textit{The signs outside the component.} Apply \hyperlink{lemma:4.3}{Lemma 4.3} to $I=[l,r]$, with base point $l$. Since $m_0=0$ on $[l,r]$, in one of the two sign cases we have, for all sufficiently small $\varepsilon>0$,
\[
\begin{aligned}
\int_a^l\omega(s)m_0(s)\,ds&\geq0,
&&l-\varepsilon<a<l,\\
\int_r^a\omega(s)m_0(s)\,ds&\leq0,
&&r<a<r+\varepsilon.
\end{aligned}
\tag{4.15}\label{eq:4.15}
\]
Suppose $m_0\leq0$ on $(l-\varepsilon,l)$. Since $\omega>0$, the first inequality in \eqref{eq:4.15} gives
\[
0\leq\int_a^l\omega(s)m_0(s)\,ds\leq0,
\qquad l-\varepsilon<a<l.
\]
Thus $m_0=0$ throughout $(l-\varepsilon,l)$, contrary to the maximality of $[l,r]$. Hence $m_0(x)>0$ for some $x\in(l-\varepsilon,l)$. The second inequality similarly gives $m_0(y)<0$ for some $y\in(r,r+\varepsilon)$. In the other sign case both inequalities reverse. Consequently, for every $\varepsilon>0$, there exist
\[
x\in(l-\varepsilon,l),\qquad y\in(r,r+\varepsilon),
\qquad m_0(x)m_0(y)<0.
\]

It follows that $T^*$ is the earliest positive zero of $j(t,l)$ among the left endpoints of the bounded components satisfying this sign condition. Indeed, $j(t,a)>0$ for every $a$ and $t<T^*$, while \eqref{eq:4.14} supplies at least one such endpoint with $j(T^*,l)=0$.

\smallskip\noindent\textit{The rate along a breaking characteristic.} Fix $a$ such that $q_a(t,a)\to0$ as $t\uparrow T^*$. By \hyperlink{lemma:4.2}{Lemma 4.2}, $j(T^*,a)=0$. By \hyperlink{lemma:4.3}{Lemma 4.3}, this zero has order $2n$ for some integer $n=n(a)\geq1$. Logarithmic differentiation at this fixed label and \eqref{eq:1.9} give
\[
(uu_x)(t,q(t,a))
=\frac{j_t(t,a)}{j(t,a)}
=-\frac{2n}{T^*-t}+O(1)
\qquad\text{as }t\uparrow T^*.
\]
This proves \eqref{eq:1.6} and completes the proof of \hyperlink{theorem:1.2}{Theorem 1.2}. \hfill$\mdlgwhtsquare$

\medskip
\noindent\begin{minipage}{\linewidth}
\hypertarget{example:4.4}{\textbf{Example 4.4}} (Even-order contact at a fixed label).
Consider the signed variable $\rho$ with $j=\rho^2$. At the label $a=0$ prescribe the terminal values
\[
 \rho(T,0)=0,\qquad U(T,0)=-\tfrac12,\qquad B(T,0)=1,
\]
where $U=u\circ q$ and $B=(u_x\circ q)\rho$ before breaking. From $2\rho_t=UB$ we obtain
\[
 \rho(t,0)=-\tfrac14(t-T)+O((t-T)^2),\qquad
 j(t,0)=\tfrac1{16}(t-T)^2+O(|t-T|^3).
\]
Figure~\ref{fig:even-contact} shows the quadratic contact of $j$ at the prescribed time $T$. The dashed cubic is also positive for $t<T$, so positivity before breaking alone permits an odd-order zero.

At any first breaking label $a_*$, identity \eqref{eq:4.13} gives
\[
j(t,a_*)=\frac{e(t,a_*)^2}{2\sqrt2\,\nu(t,a_*)f(t,a_*)},
\qquad \nu(T^*,a_*)f(T^*,a_*)>0.
\]
Thus if the analytic factor $e(\cdot,a_*)$ vanishes to order $n$ at $T^*$, then $j(\cdot,a_*)$ vanishes to order $2n$.
\begin{center}
\includegraphics[width=.91\linewidth]{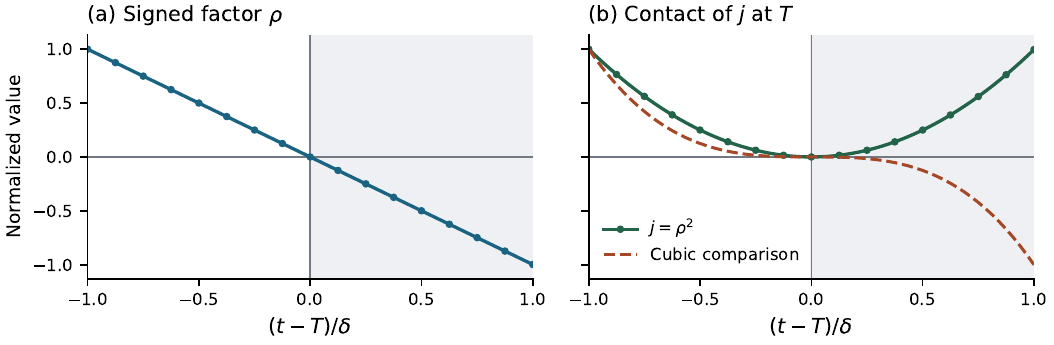}
\end{center}
\captionof{figure}{Left: the computed signed factor $\rho(t,0)$. Right: its square $j(t,0)$ (solid) and the comparison cubic $-((t-T)/\delta)^3$ (dashed), where $\delta=0.002$. Each solid curve is normalized by its value at $T-\delta$. Shading marks the continuation of the signed variables. The terminal profiles are evolved by fourth-order Runge--Kutta with $|\Delta t|=\delta/32$ and trapezoidal quadrature on $[-12,12]$ with spacing $1/256$.}
\label{fig:even-contact}
\end{minipage}

\section{The spatial blow-up rate and concentration at first breaking}

Let $u_0\in H^s(\mathbb R)$, $s>5/2$, and suppose that $T=T^*<\infty$. Along the characteristic $q$, write
\[
\rho=q_a^{1/4}=\sqrt j,\qquad U=u\circ q,\qquad B=(u_x\circ q)\rho.
\]
For $0\leq t<T$, \eqref{eq:1.4} and \eqref{eq:2.4} give
\[
2\rho_t=UB,\qquad U_a=B\rho^3,\qquad
(uu_x)\circ q=2\frac{\rho_t}{\rho}.
\tag{5.1}\label{eq:5.1}
\]

We first determine the terminal values needed below. Write $Y=((u-u_x)\circ q)\rho$, so that $B=U\rho-Y$. By \eqref{eq:2.9} and \eqref{eq:5.1}, at each fixed label,
\[
 2\rho_t=U^2\rho-UY,\qquad
 2Y_t=(L\circ q)\rho-U^2Y .
\]
The bound on $U$ follows from \eqref{eq:2.3}, and \eqref{eq:2.7} with H\"older's inequality gives $\|L(t)\|_\infty\leq C\|u(t)-u_x(t)\|_4^3\leq C$. Hence
\[
 \bigl|\partial_t(\rho^2+Y^2)\bigr|\leq C(\rho^2+Y^2),\qquad
 e^{-Ct}\bigl(1+Y(0,a)^2\bigr)
 \leq (\rho^2+Y^2)(t,a)
 \leq e^{Ct}\bigl(1+Y(0,a)^2\bigr),
\]
since $\rho(0,a)=1$. As $Y(0,\cdot)=u_0-u_0'$ is bounded, the system bounds $\rho_t,Y_t$ uniformly up to $T$. Thus $\rho(t,\cdot),Y(t,\cdot)$ converge uniformly as $t\uparrow T$, and their terminal values are continuous in $a$. At each first breaking label $a$, $\rho(T,a)=0$ and $U$ is bounded, whence
\[
 B(T,a)=\lim_{t\uparrow T}(U\rho-Y)(t,a)=-Y(T,a),
 \qquad |B(T,a)|^2\geq e^{-CT}.
\]
At every other label, \eqref{eq:4.2} gives $U^2=-\partial_t\log\nu$. The positivity and time analyticity of $\nu$ give a limit for $U^2$ at $T$. If it is positive, $U$ has a fixed sign near $T$ by continuity. If it is zero, $U\to0$. Consequently $B$ is uniformly bounded and has a terminal value at every label.

\subsection{The spatial infimum of \texorpdfstring{$uu_x$}{u uₓ}}

Fix a first breaking label $a_*$. By \hyperlink{lemma:4.3}{Lemma 4.3}, $\nu f$ is bounded below by a positive constant on a closed rectangle $[T-\delta,T]\times J$, with $a_*$ in the interior of $J$. By \eqref{eq:4.13}, $e$ has a fixed sign $\sigma$ on $[T-\delta,T)\times J$, and
\[
\rho(t,a)=\frac{\sigma e(t,a)}{\sqrt{2\sqrt2\,\nu(t,a)f(t,a)}} .
\]
All time derivatives of the right-hand side are continuous on the rectangle. Indeed, on the fixed interval of \hyperlink{lemma:4.2}{Lemma 4.2} the kernel in \eqref{eq:4.7} can be differentiated to any order in $t$: each derivative of $z(\tau)=e^{-\tau K^*}u_0$ is continuous in $H^{\min\{s,3\}}$ and bounded on compact time intervals. Cauchy--Schwarz in the spatial integral gives joint continuity in $(t,a)$ of the differentiated kernels in $L^2((0,1)^2)$. By \eqref{eq:4.8} and differentiation of $AA^{-1}=I$, the time derivatives of $A^{-1}$ are jointly continuous in operator norm. The same conclusion for the scalar factors $\nu,e,f$ follows from \eqref{eq:4.6} and their integral formulas in \hyperlink{lemma:4.3}{Lemma 4.3}. In particular, Taylor estimates in $t$ for $\rho$ are uniform on $J$.

At $(T,a_*)$ we have $\rho=0$ and $Y\ne0$. By the uniform bound on $U$ and continuity of $\rho,Y$, we may shrink the rectangle so that $|2U\rho-Y|\geq c>0$ for $t<T$. Differentiating $2\rho_t=U^2\rho-UY$ at $t<T$ gives
\[
(2U\rho-Y)U_t=2\rho_{tt}-U^2\rho_t+UY_t,
\qquad B_t=U_t\rho+U\rho_t-Y_t.
\]
The right-hand side of the first identity is bounded uniformly there. Hence $U_t,B_t$ are bounded, $U,B$ have continuous terminal values on $J$, and
\[
\sup_{a\in J}\bigl(|U(T-h,a)-U(T,a)|+|B(T-h,a)-B(T,a)|\bigr)\leq Ch,
\qquad 0<h<\delta .
\]
Passing to the limit in the integral of $U_a=B\rho^3$ yields
\[
 U(T,b)-U(T,a)=\int_a^b B(T,y)\rho(T,y)^3\,dy,\qquad a,b\in J.
\]
These estimates hold near each compact interval of first breaking labels by a finite covering.

Put $h=T-t$. At each first breaking label $a$, \hyperlink{theorem:1.2}{Theorem 1.2} gives a zero of order $2n(a)$ for $j(\cdot,a)$, hence a one-sided zero of order $n(a)$ for $\rho(\cdot,a)$. The breaking labels form a compact set by \eqref{eq:4.4}. Since $\partial_t^{n(a)}\rho(T,\cdot)$ stays nonzero near $a$, a finite covering gives
\[
N=\max\{n(a):j(T,a)=0\}<\infty.
\]
Evaluating \eqref{eq:1.6} at a label of order $N$, we obtain
\[
\inf_{x\in\mathbb R}(uu_x)(T-h,x)
\leq-\frac{2N}{h}+O(1).
\tag{5.2}\label{eq:5.2}
\]
For the reverse bound, the label approaching the infimum may vary with $h$.

\medskip\noindent\hypertarget{lemma:5.1}{\textbf{Lemma 5.1.}} \textit{Let $a_*$ be a first breaking label of order $n\geq2$, and let $I=[l,r]$ be the full preimage of $q(T,a_*)$ under $q(T,\cdot)$, allowing $l=r$. Every label in $I$ has order $n$. Let $c(a_*)>0$ be the leading coefficient of $\rho(T-h,a_*)$, and put}
\[
c(a)=c(a_*)\frac{B(T,a)}{B(T,a_*)}.
\]
\textit{Then $c>0$ in a neighborhood of $I$, and uniformly there,}
\[
\begin{aligned}
\rho(T-h,a)
 &=\rho(T,a)-h\rho_t(T,a)+c(a)h^n
   +O\!\left(h^2|\rho_t(T,a)|+h^{n+1}\right),\\
-h\rho_t(T-h,a)
 &=-h\rho_t(T,a)+nc(a)h^n
   +O\!\left(h^2|\rho_t(T,a)|+h^{n+1}\right).
\end{aligned}
\tag{5.3}\label{eq:5.3}
\]
\textit{In the exterior one-sided neighborhoods of $I$, $\rho_t(T,a)<0$ to the left of $l$, whereas $\rho_t(T,a)>0$ and $\rho(T,a)>0$ to the right of $r$. Only finitely many spatial points have a first breaking label of order at least two.}

\noindent\textit{Proof.}

\smallskip\noindent\textit{Step 1. Expansion near the breaking interval.} By the full-preimage conclusion proved after \eqref{eq:4.14}, $\rho(T,\cdot)=0$ on $I$. Since $\rho_t(T,a_*)=0$, \eqref{eq:5.1} gives
\[
U(T,a_*)=\frac{2\rho_t(T,a_*)}{B(T,a_*)}=0,\qquad
U_a(T,\cdot)=B(T,\cdot)\rho(T,\cdot)^3=0\quad\text{on }I.
\]
Thus $U(T,\cdot)=0$ on $I$. Choose a bounded interval containing $I$ in its interior on which $B(T,\cdot)$ has one sign and is bounded away from zero. At $a_*$, Taylor's formula gives
\[
\begin{aligned}
\rho(T-h,a_*)&=c(a_*)h^n+O(h^{n+1}),\\
U(T-h,a_*)&=\frac{2\rho_t(T-h,a_*)}{B(T-h,a_*)}
=-\frac{2nc(a_*)}{B(T,a_*)}h^{n-1}+O(h^n).
\end{aligned}
\tag{5.4}\label{eq:5.4}
\]

Fix $a$ in this interval and let $J$ be the interval with endpoints $a_*,a$. Since $U_a(T,\cdot)$ has one sign,
\[
\sup_{b\in J}|U(T,b)|=|U(T,a)|,\qquad
\int_J\rho(T,y)^3\,dy\leq C|U(T,a)|.
\]
For fixed $h>0$ sufficiently small, set
\[
D_h=\sup_{\substack{0\leq\tau\leq h\\ b\in J}}
|\rho(T-\tau,b)-\rho(T,b)|.
\]
Integrating $U_a=B\rho^3$ between $a_*$ and $b\in J$ at times $T-\tau$ and $T$, we find
\[
\begin{aligned}
&|U(T-\tau,b)-U(T-\tau,a_*)-U(T,b)|\\
&\quad\leq
 \int_J |B(T-\tau,y)-B(T,y)|\,\rho(T,y)^3\,dy\\
&\qquad+C\int_J|\rho(T-\tau,y)^3-\rho(T,y)^3|\,dy\\
&\quad\leq Ch|U(T,a)|+CD_h .
\end{aligned}
\]
By $2\rho_t=UB$ and \eqref{eq:5.4},
\[
\begin{aligned}
D_h
&\leq C\int_0^h\sup_{b\in J}|U(T-\tau,b)|\,d\tau\\
&\leq C\bigl(h^n+h|U(T,a)|\bigr)+ChD_h.
\end{aligned}
\]
The constants are independent of $a,h$. Absorbing the last term and taking $b=a$, $\tau=h$ in the preceding estimate yields
\[
U(T-h,a)
=U(T,a)-\frac{2nc(a_*)}{B(T,a_*)}h^{n-1}
 +O\!\left(h|U(T,a)|+h^n\right).
\]
Multiplication by $B(T-h,a)/2$ gives
\[
\rho_t(T-h,a)
=\rho_t(T,a)-nc(a)h^{n-1}
 +O\!\left(h|\rho_t(T,a)|+h^n\right).
\]
This proves the second line of \eqref{eq:5.3}. Integration in $h$ gives the first. On $I$, both terminal terms vanish, so
\[
\rho(T-h,a)=c(a)h^n+O(h^{n+1}),\qquad c(a)>0.
\]

\smallskip\noindent\textit{Step 2. Signs at the endpoints.} Since $U(T,r)=0$, \eqref{eq:5.1} gives
\[
2\rho_t(T,a)
=B(T,a)\int_r^a B(T,y)\rho(T,y)^3\,dy.
\]
For $a\notin I$, the full-preimage conclusion after \eqref{eq:4.14} gives
\[
0<|q(T,a)-q(T,r)|
=\left|\int_r^a\rho(T,y)^4\,dy\right|.
\]
Thus $\rho(T,\cdot)$ is positive somewhere between $r$ and $a$. Since $B(T,a)B(T,y)>0$ near $I$, it follows that
\[
\rho_t(T,a)<0\quad(a<l),\qquad
\rho_t(T,a)>0\quad(a>r)
\]
in the respective exterior neighborhoods. On the right, $\rho(T,a)=0$ would imply
\[
\rho(T-h,a)=-h\rho_t(T,a)+O(h^2)<0
\]
for small $h>0$. Hence $\rho(T,a)>0$ there.

At every breaking label of order at least two, $\rho_t(T,a)=0$. The strict signs just proved therefore exclude any such label outside $I$ in this neighborhood. A finite covering of the compact set of higher-order breaking labels proves the last assertion. \hfill$\mdlgwhtsquare$

\medskip\noindent\hypertarget{proposition:5.2}{\textbf{Proposition 5.2.}} \textit{The limit}
\[
\lim_{t\uparrow T}(T-t)\inf_{x\in\mathbb R}(uu_x)(t,x)=-2N
\tag{5.5}\label{eq:5.5}
\]
\textit{holds if and only if every interval $I=[l,r]$ of order $n\geq2$ in \hyperlink{lemma:5.1}{Lemma 5.1} satisfies}
\[
\limsup_{a\downarrow r}
\frac{\rho_t(T,a)}
     {c(r)^{1/n}\rho(T,a)^{1-1/n}}
\leq
\inf_{z>0}\frac{N+(N-n)z^n}{(N-1)z}.
\tag{5.6}\label{eq:5.6}
\]
\textit{At an interval of maximal order $n=N\geq2$, condition \eqref{eq:5.6} reduces to}
\[
\rho_t(T,a)^N=o\!\left(\rho(T,a)^{N-1}\right)
\qquad(a\downarrow r).
\tag{5.7}\label{eq:5.7}
\]
\textit{If $N=1$, \eqref{eq:5.5} always holds.}

\noindent\textit{Proof.} Since $q(T-h,\cdot)$ is onto, \eqref{eq:5.1} gives
\[
h\inf_{x\in\mathbb R}(uu_x)(T-h,x)
=-2\sup_{a\in\mathbb R}
\frac{-h\rho_t(T-h,a)}{\rho(T-h,a)}.
\tag{5.8}\label{eq:5.8}
\]

\smallskip\noindent\textit{Step 1. Regular and first-order labels.} Outside any neighborhood of the breaking set, \eqref{eq:4.4} and compactness give a uniform positive lower bound for $j(T-h,\cdot)$ for small $h$. The bound for $j_t$ in \eqref{eq:4.4} then gives
\[
\left|\frac{h\rho_t(T-h,a)}{\rho(T-h,a)}\right|
=\frac h2\left|\frac{j_t(T-h,a)}{j(T-h,a)}\right|
\leq Ch.
\]

Near a first-order label, $-\rho_t(T,a)\geq\delta>0$ for some $\delta$. Uniformly there,
\[
\begin{aligned}
\rho(T-h,a)
 &=\rho(T,a)-h\rho_t(T,a)+O(h^2)\geq\tfrac12\delta h,\\
-h\rho_t(T-h,a)-\rho(T-h,a)
 &=-\rho(T,a)+O(h^2)\leq Ch^2.
\end{aligned}
\]
Hence the quotient in \eqref{eq:5.8} is at most $1+Ch$.

\smallskip\noindent\textit{Step 2. The endpoints of a higher-order interval.} Let $I=[l,r]$ have order $n\geq2$. We first estimate the quotient wherever \eqref{eq:5.3} holds and $\rho_t(T,a)\leq C_0\rho(T,a)$ with a common constant $C_0\geq0$. For small $h$,
\[
 \rho(T,a)-h\rho_t(T,a)
 \geq \tfrac12\bigl(\rho(T,a)+h|\rho_t(T,a)|\bigr).
\]
Shrink the neighborhood of $I$ so that $c(a)$ is bounded below by a positive constant. Absorbing the remainder in the first line of \eqref{eq:5.3} and subtracting $n$ times that line from the second gives
\[
\begin{aligned}
 \rho(T-h,a)&\geq C^{-1}\bigl(\rho(T,a)+h|\rho_t(T,a)|+h^n\bigr),\\
 -h\rho_t(T-h,a)-n\rho(T-h,a)
 &=-n\rho(T,a)+(n-1)h\rho_t(T,a)
   +O\!\left(h^2|\rho_t(T,a)|+h^{n+1}\right)\\
 &\leq C\bigl(h^2|\rho_t(T,a)|+h^{n+1}\bigr).
\end{aligned}
\]
Division gives $-h\rho_t(T-h,a)/\rho(T-h,a)\leq n+Ch$ uniformly on these labels. \hyperlink{lemma:5.1}{Lemma 5.1} gives $\rho_t(T,a)\leq0$ on $I$ and immediately to its left, so the estimate applies there with $C_0=0$.

It remains to consider $a\downarrow r$. By \hyperlink{lemma:5.1}{Lemma 5.1}, both $\rho(T,a)$ and $\rho_t(T,a)$ are positive there. Put
\[
d=\frac{\rho_t(T,a)}{c(a)^{1/n}\rho(T,a)^{1-1/n}},
\qquad
h=z\left(\frac{\rho(T,a)}{c(a)}\right)^{1/n}.
\]
Dividing \eqref{eq:5.3} by $\rho(T,a)$, we obtain
\[
\begin{aligned}
\frac{\rho(T-h,a)}{\rho(T,a)}
 &=1-dz+z^n+O\!\left(h(dz+z^n)\right),\\
\frac{-h\rho_t(T-h,a)}{\rho(T,a)}
 &=nz^n-dz+O\!\left(h(dz+z^n)\right).
\end{aligned}
\tag{5.9}\label{eq:5.9}
\]
Taking $z=1$ in the first line gives $0<2-d+O(h(d+1))$, so $d$ stays bounded as $a\downarrow r$. Since $c(a)\to c(r)>0$, its upper limit equals the left-hand side of \eqref{eq:5.6}.

Suppose first that \eqref{eq:5.5} holds. By \eqref{eq:5.8}, the second line of \eqref{eq:5.9} is at most $N+o(1)$ times the first. For fixed $z>0$, we have $h\to0$ as $a\downarrow r$. Consequently,
\[
(N-1)dz\leq N+(N-n)z^n+o(1).
\]
Taking the upper limit as $a\downarrow r$, followed by the infimum over $z>0$, proves \eqref{eq:5.6}.

Conversely, assume \eqref{eq:5.6}. Given $\varepsilon>0$, for all $a>r$ sufficiently close to $r$,
\[
(N-1)(d-\varepsilon)z\leq N+(N-n)z^n
\qquad(z>0).
\]
If $n=N$, letting $z\to\infty$ gives $d\leq\varepsilon$. If $n<N$, replacing $z$ by $\bigl(N/(N-n)\bigr)^{1/n}z$ gives
\[
(d-\varepsilon)z
\leq\frac{N^{1-1/n}(N-n)^{1/n}}{N-1}(1+z^n).
\]
The coefficient is strictly less than one, since
\[
N^{1-1/n}(N-n)^{1/n}
<\left(1-\frac1n\right)N+\frac1n(N-n)=N-1.
\]
Using $z\leq1+z^n$, we obtain in both cases, for sufficiently small $\varepsilon$,
\[
1-dz+z^n\geq\delta(1+z^n),\qquad z>0,
\tag{5.10}\label{eq:5.10}
\]
with $\delta>0$ independent of $a,z,\varepsilon$. Moreover,
\[
(nz^n-dz)-N(1-dz+z^n)
\leq(N-1)\varepsilon z
\leq(N-1)\varepsilon(1+z^n).
\]
The errors in \eqref{eq:5.9} are bounded by $Ch(1+z^n)$ since $d$ is bounded. By \eqref{eq:5.10}, the first line of \eqref{eq:5.9} is at least $\tfrac12\delta(1+z^n)$ for small $h$. Subtracting $N$ times that line from the second and dividing by the first gives
\[
 \frac{-h\rho_t(T-h,a)}{\rho(T-h,a)}-N
 \leq \frac{(N-1)\varepsilon z+Ch(1+z^n)}
                {\tfrac12\delta(1+z^n)}
 \leq C(\varepsilon+h).
\]
This bound is uniform in $z>0$, including when $a=a(h)\downarrow r$.

Fix $\varepsilon>0$ sufficiently small. First choose an open neighborhood of each higher-order interval on which Step 2 applies with this $\varepsilon$. There are only finitely many such intervals by \hyperlink{lemma:5.1}{Lemma 5.1}, so the constant multiplying $\varepsilon$ can be chosen independently of the interval and of $\varepsilon$. The remaining breaking labels form a compact set of first-order labels. Cover it by finitely many first-order neighborhoods from Step 1. On the complement of the resulting cover, the regular-label estimate in Step 1 applies. Thus, for $0<h<h_\varepsilon$,
\[
\sup_{a\in\mathbb R}\frac{-h\rho_t(T-h,a)}{\rho(T-h,a)}
\leq N+C\varepsilon+C_\varepsilon h.
\]
Keeping this cover fixed and taking $h\downarrow0$ gives an upper limit at most $N+C\varepsilon$. Letting $\varepsilon\downarrow0$ gives
\[
\limsup_{h\downarrow0}\sup_{a\in\mathbb R}
\frac{-h\rho_t(T-h,a)}{\rho(T-h,a)}\leq N.
\]
Equations \eqref{eq:5.2} and \eqref{eq:5.8} prove \eqref{eq:5.5}. For $n=N$, the right-hand side of \eqref{eq:5.6} is zero, which gives \eqref{eq:5.7}. \hfill$\mdlgwhtsquare$

\medskip\noindent\hypertarget{corollary:5.3}{\textbf{Corollary 5.3.}} \textit{Suppose that $N=1$ or that $m_0$ changes sign only finitely many times on each bounded interval. Then}
\[
\inf_{x\in\mathbb R}(uu_x)(t,x)
=-\frac{2N}{T-t}+O(1)
\qquad(t\uparrow T).
\tag{5.11}\label{eq:5.11}
\]

\noindent\textit{Proof.} If $N=1$, a finite covering and Step 1 of \hyperlink{proposition:5.2}{Proposition 5.2} give
\[
\sup_a\frac{-h\rho_t(T-h,a)}{\rho(T-h,a)}\leq1+Ch.
\]
The lower bound in \eqref{eq:5.11} follows from \eqref{eq:5.8}, and the upper bound follows from \eqref{eq:5.2}.

Suppose now that $N\geq2$ and $m_0$ changes sign only finitely many times on each bounded interval. Fix an interval $I=[l,r]$ of order $n\geq2$. Step 2 of \hyperlink{proposition:5.2}{Proposition 5.2} gives the bound $n+Ch$ on $I$ and to its left.

Choose $\eta>0$ so that $m_0$ has one weak sign on $(r,r+\eta)$. By \eqref{eq:4.13} and the integrating-factor identity in the proof of \hyperlink{lemma:4.3}{Lemma 4.3},
\[
\rho(T,a)\asymp
\left|\int_r^a\omega(y)m_0(y)\,dy\right|,
\qquad r<a<r+\eta,
\]
where $\omega>0$. The absolute value on the right is nondecreasing in $a$. Hence
\[
\sup_{r\leq y\leq a}\rho(T,y)\leq C\rho(T,a).
\]
Since $U(T,r)=0$, \eqref{eq:5.1} gives
\[
0<\rho_t(T,a)
=\frac{B(T,a)}2\int_r^a B(T,y)\rho(T,y)^3\,dy
\leq C(a-r)\rho(T,a)^3.
\tag{5.12}\label{eq:5.12}
\]

Since $\rho(T,\cdot)$ is bounded near $r$, \eqref{eq:5.12} gives $\rho_t(T,a)\leq C_0\rho(T,a)$ on $(r,r+\eta)$ with a common $C_0$. Step 2 of \hyperlink{proposition:5.2}{Proposition 5.2} therefore gives $-h\rho_t(T-h,a)/\rho(T-h,a)\leq n+Ch$ on the right as well.
Combining the two sides of each higher-order interval with Step 1 of \hyperlink{proposition:5.2}{Proposition 5.2} yields
\[
\inf_x(uu_x)(T-h,x)\geq-\frac{2N}{h}-C.
\]
The upper bound follows from \eqref{eq:5.2}. \hfill$\mdlgwhtsquare$

\subsection{Concentration of the quartic slope measure}

\noindent\hypertarget{proposition:5.4}{\textbf{Proposition 5.4.}} \textit{Let $u_0\in H^s(\mathbb R)$ with $s>5/2$ and $T=T^*<\infty$. As $t\uparrow T$, the measures $u_x(t,x)^4\,dx$ converge against $C_0(\mathbb R)$ to the finite measure $\mu=q(T,\cdot)_\#(B(T,a)^4\,da)$. If $x_*$ is a breaking point with}
\[
\{a:q(T,a)=x_*\}=[l,r],
\]
\textit{then}
\[
\mu(\{x_*\})=\int_l^r B(T,a)^4\,da.
\tag{5.13}\label{eq:5.13}
\]
\textit{In particular, $x_*$ carries positive mass if and only if $l<r$.}

\noindent\textit{Proof.} By Fatou's lemma, \eqref{eq:2.3}, and $q_a=\rho^4$,
\[
 \int_{\mathbb R}B(T,a)^4\,da
 \leq\liminf_{t\uparrow T}\int_{\mathbb R}B(t,a)^4\,da
 =\liminf_{t\uparrow T}\|u_x(t)\|_4^4<\infty.
\]
For $\varphi\in C_c(\mathbb R)$, the change of variables in \eqref{eq:1.10} gives
\[
\int_{\mathbb R}\varphi(x)u_x(t,x)^4\,dx
=\int_{\mathbb R}\varphi(q(t,a))B(t,a)^4\,da.
\tag{5.14}\label{eq:5.14}
\]
By Section 2.2, $0\leq q(t,a)-a\leq TE(0)/2$. The integrands on the right are therefore supported in a common compact interval. Dominated convergence gives
\[
\int_{\mathbb R}\varphi\,d\mu
=\int_{\mathbb R}\varphi(q(T,a))B(T,a)^4\,da.
\]
The uniform mass bound in \eqref{eq:2.3} extends convergence to $C_0(\mathbb R)$. Thus $\mu$ is the pushforward of $B(T,a)^4\,da$ under $q(T,\cdot)$. Since the preimage of $\{x_*\}$ is $[l,r]$, we obtain
\[
\mu(\{x_*\})
=\int_{\{a:\,q(T,a)=x_*\}}B(T,a)^4\,da
=\int_l^r B(T,a)^4\,da.
\]
Since $B(T,\cdot)\ne0$ on $[l,r]$, this mass is positive exactly when $l<r$. \hfill$\mdlgwhtsquare$

\medskip\noindent\hypertarget{corollary:5.5}{\textbf{Corollary 5.5.}} \textit{Under the assumptions of \hyperlink{proposition:5.4}{Proposition 5.4}, let $I=[l,r]$, $l<r$, be the full preimage of a breaking point $x_*$. Put $h=T-t$. All labels in $I$ have the same order $n\geq1$. Let $c(a)>0$ be the leading coefficient of $\rho(T-h,a)$ on $I$, and put}
\[
L_I=\int_l^r c(a)^4\,da.
\]
\textit{Then}
\[
q(T-h,r)-q(T-h,l)=L_Ih^{4n}+O(h^{4n+1}).
\tag{5.15}\label{eq:5.15}
\]
\textit{For every $\varphi\in C_c(\mathbb R)$,}
\[
\lim_{h\downarrow0}
\int_{\mathbb R}
\varphi\!\left(\frac{x-q(T-h,l)}{h^{4n}}\right)
u_x(T-h,x)^4\,dx
=
\frac{\mu(\{x_*\})}{L_I}\int_0^{L_I}\varphi(y)\,dy.
\tag{5.16}\label{eq:5.16}
\]

\noindent\textit{Proof.} If $I$ contains a label of order $n\geq2$, the local expansion in Step 1 of the proof of \hyperlink{lemma:5.1}{Lemma 5.1} gives, uniformly on $I$,
\[
\rho(T-h,a)=c(a)h^n+O(h^{n+1}),\qquad
\frac{B(T,a)}{c(a)}=\frac{B(T,l)}{c(l)}.
\]
If $I$ contains a first-order label, then $\rho(T,\cdot)=0$ and $U_a(T,\cdot)=0$ on $I$. Hence
\[
2\rho_t(T,a)=U(T,l)B(T,a),\qquad a\in I.
\]
At the first-order label, the left-hand side is nonzero, so $U(T,l)\ne0$. Since $B(T,\cdot)\ne0$ throughout $I$, every label has order one. Taylor's formula gives the same expansion and constant-ratio identity with
\[
c(a)=-\tfrac12U(T,l)B(T,a)>0.
\]

Integrating $q_a=\rho^4$, we obtain, uniformly for $a\in I$,
\[
\frac{q(T-h,a)-q(T-h,l)}{h^{4n}}
=\int_l^a c(b)^4\,db+O(h).
\]
Taking $a=r$ proves \eqref{eq:5.15}. For each fixed $a\notin I$, the full-preimage conclusion after \eqref{eq:4.14} gives
\[
q(T,a)\ne x_*,
\qquad
\frac{|q(T-h,a)-q(T-h,l)|}{h^{4n}}\longrightarrow\infty.
\]
Let $\operatorname{supp}\varphi\subset[-R,R]$ and $D=TE(0)/2$. Since $0\leq q(T-h,b)-b\leq D$ for every label $b$, we have
\[
 |a-l|\leq |q(T-h,a)-q(T-h,l)|+D .
\]
For $0<h<\min\{1,T\}$, the uniform bound on $B$ therefore gives
\[
\left|\varphi\!\left(\frac{q(T-h,a)-q(T-h,l)}{h^{4n}}\right)
 B(T-h,a)^4\right|
\leq C\|\varphi\|_\infty\,\mathbf 1_{[l-R-D,\,l+R+D]}(a).
\]
This majorant is integrable and independent of $h$. Changing variables as in \eqref{eq:5.14} and applying dominated convergence, we find that the limit on the left of \eqref{eq:5.16} equals
\[
\int_l^r\varphi\!\left(\int_l^a c(b)^4\,db\right)B(T,a)^4\,da.
\]
Since $B(T,\cdot)^4/c(\cdot)^4$ is constant on $I$, \eqref{eq:5.13} gives
\[
\frac{B(T,a)^4}{c(a)^4}
=\frac{\displaystyle\int_l^r B(T,b)^4\,db}
       {\displaystyle\int_l^r c(b)^4\,db}
=\frac{\mu(\{x_*\})}{L_I}.
\]
The substitution $y=\int_l^a c(b)^4\,db$ proves \eqref{eq:5.16}. \hfill$\mdlgwhtsquare$

\medskip\noindent\textbf{Acknowledgments.} Zhaoyang Yin was partially supported by the National Natural Science Foundation of China (Grant No. 12571261).

\medskip\noindent\textbf{Conflict of interest.} The authors declare that they have no conflict of interest.

\medskip\noindent\textbf{Data availability statement.} No empirical datasets were generated or analysed during the current study. The accompanying script reproduces Figure~\ref{fig:even-contact}.


\begin{thebibliography}{20}
\phantomsection
\addcontentsline{toc}{section}{References}
\setlength{\itemsep}{3.5pt}
\bibitem{1} V. Novikov, Generalizations of the Camassa--Holm equation, \emph{J. Phys. A} \textbf{42} (2009), 342002.
\bibitem{2} A. N. W. Hone and J. P. Wang, Integrable peakon equations with cubic nonlinearity, \emph{J. Phys. A} \textbf{41} (2008), 372002.
\bibitem{3} L. Ni and Y. Zhou, Well-posedness and persistence properties for the Novikov equation, \emph{J. Differential Equations} \textbf{250} (2011), 3002--3021.
\bibitem{4} X. Wu and Z. Yin, Well-posedness and global existence for the Novikov equation, \emph{Ann. Sc. Norm. Super. Pisa Cl. Sci.} (5) \textbf{11} (2012), 707--727.
\bibitem{5} Z. Jiang and L. Ni, Blow-up phenomenon for the integrable Novikov equation, \emph{J. Math. Anal. Appl.} \textbf{385} (2012), 551--558.
\bibitem{6} S. Lai, N. Li, and Y. Wu, The existence of global strong and weak solutions for Novikov equation, \emph{J. Math. Anal. Appl.} \textbf{399} (2013), 682--691.
\bibitem{7} W. Yan, Y. Li, and Y. Zhang, The Cauchy problem for the Novikov equation, \emph{NoDEA Nonlinear Differential Equations Appl.} \textbf{20} (2013), 1157--1169.
\bibitem{8} Z. Guo, X. Liu, L. Molinet, and Z. Yin, Ill-posedness of the Camassa--Holm and related equations in the critical space, \emph{J. Differential Equations} \textbf{266} (2019), 1698--1707.
\bibitem{9} R. M. Chen, F. Guo, Y. Liu, and C. Qu, Analysis on the blow-up of solutions to a class of integrable peakon equations, \emph{J. Funct. Anal.} \textbf{270} (2016), 2343--2374.
\bibitem{10} M. Zhu, Y. Zhou, and Y. Jin, Blow-up phenomena for the generalized Novikov equation with cubic nonlinearity, \emph{J. Nonlinear Math. Phys.} \textbf{32} (2025), 100.
\bibitem{11} X. Wu and Z. Yin, Global weak solutions for the Novikov equation, \emph{J. Phys. A} \textbf{44} (2011), 055202.
\bibitem{13} R. Zheng, Z. Yin, and B. Guo, Global weak solutions to the Novikov equation by viscous approximation, \emph{Nonlinear Anal. Real World Appl.} \textbf{70} (2023), 103767.
\bibitem{14} G. Chen, R. M. Chen, and Y. Liu, Existence and uniqueness of the global conservative weak solutions for the integrable Novikov equation, \emph{Indiana Univ. Math. J.} \textbf{67} (2018), 2393--2433.
\bibitem{15} S. Zhou, L. Yang, and C. Mu, Global dissipative solutions of the Novikov equation, \emph{Commun. Math. Sci.} \textbf{16} (2018), 1615--1633.
\bibitem{16} H. Cai, G. Chen, R. M. Chen, and Y. Shen, Lipschitz metric for the Novikov equation, \emph{Arch. Ration. Mech. Anal.} \textbf{229} (2018), 1091--1137.
\bibitem{17} Z. He, W. Luo, and Z. Yin, Generic singularity behavior of conservative solutions to the Novikov equation, arXiv:2308.04107 (2023).
\bibitem{18} Y. Kim, D. Koo, B. Kwon, and W. Shim, Stable $C^{7/9}$ cusp formation for the Novikov equation, arXiv:2608.29236 (2026).
\bibitem{LuoYeYin2026}
Z. Luo, W. Ye and Z. Yin,
A sharp criterion for finite-time blow-up and global existence
in the Degasperis--Procesi equation,
arXiv:2611.39877 (2026).
\bibitem{20} Y. Arlinski\u{\i} and E. Tsekanovski\u{\i}, Non-self-adjoint Jacobi matrices with a rank-one imaginary part, arXiv:math/0602033 (2006).
\end{thebibliography}
\end{document}